\documentclass[11pt]{amsart}

\usepackage[
  a4paper,
  margin=1.7cm,
  includeheadfoot
]{geometry}

\makeatletter

\renewcommand{\section}{%
  \@startsection{section}{1}%
  \z@
  {2.2\linespacing\@plus\linespacing}%
  {1.0\linespacing}
  {\normalfont\Large\scshape\bfseries}%
}

\renewcommand{\subsection}{%
  \@startsection{subsection}{2}%
  \z@%
  {1.5\linespacing\@plus.7\linespacing}%
  {0.7\linespacing}%
  {\normalfont\large\bfseries}%
}
\makeatother

\usepackage{hyperref}

\usepackage[T1]{fontenc}
\usepackage{amsmath,amssymb,amsfonts,mathtools}
\usepackage{amsthm}
\usepackage{xcolor}
\usepackage{booktabs}
\usepackage{enumitem}
\usepackage{tikz}
\usetikzlibrary{calc}

\newtheorem{theorem}{Theorem}[section]
\newtheorem{lemma}[theorem]{Lemma}
\newtheorem{proposition}[theorem]{Proposition}
\newtheorem{corollary}[theorem]{Corollary}
\newtheorem{conjecture}[theorem]{Conjecture}

\newtheorem{question}[theorem]{Question}

\theoremstyle{definition}
\newtheorem{definition}[theorem]{Definition} 
\newtheorem{remark}[theorem]{Remark}
\newtheorem{example}[theorem]{Example}

\newtheorem{problem}[theorem]{Problem}

\newcommand{\PP}{\mathbb{P}}
\newcommand{\CC}{\mathbb{C}}
\newcommand{\RR}{\mathbb{R}}
\newcommand{\QQ}{\mathbb{Q}}
\newcommand{\FF}{\mathbb{F}}
\newcommand{\ZZ}{\mathbb{Z}}
\newcommand{\LL}{\mathcal{L}}
\newcommand{\CL}{C_{\mathcal{L}}}
\newcommand{\GLL}{G_{\mathcal{L}}}
\DeclareMathOperator{\PGL}{PGL}
\DeclareMathOperator{\PSL}{PSL}
\DeclareMathOperator{\GL}{GL}
\DeclareMathOperator{\tr}{tr}
\DeclareMathOperator{\Hom}{Hom}
\DeclareMathOperator{\Aut}{Aut}
\DeclareMathOperator{\reg}{reg}
\DeclareMathOperator{\ev}{ev}
\DeclareMathOperator{\ch}{char}

\title[When is the general projection a complete intersection?]{When is the general projection of a finite set of points a complete intersection?}

\author{Giuseppe Favacchio}
\address[Giuseppe Favacchio]{Dipartimento di Ingegneria, Universit\`a degli Studi di Palermo, Viale delle Scienze, Palermo, 90128, Italy}
\email{giuseppe.favacchio@unipa.it}



\begin{document}

\begin{abstract}A finite set of points $Z\subset\PP^n$ is called \emph{geproci} if its projection from a general point to a hyperplane is a complete intersection. The question of whether nondegenerate examples exist was raised in 2011, and since then the topic has developed into a meeting point of classical projective geometry, commutative algebra, finite group theory, finite geometry and, somewhat unexpectedly, the foundations of quantum mechanics. This survey, aimed at graduate students, introduces the basic examples (grids, the $D_4$, $F_4$ and $H_4$ configurations, half grids) and then follows four threads: Artin--Schreier configurations on concurrent lines in positive characteristic, which give geproci sets in every projective dimension; the groupoid of a configuration of skew lines and the resulting realization problem for finite subgroups of $\PGL_2(K)$; reflection configurations of the complex reflection groups in dimension four; and the appearance of geproci configurations among Kochen--Specker sets. We close with a list of open problems.
\end{abstract}

\maketitle

\section{Introduction}\label{sec:intro}

Take a finite set of points $Z$ in projective space $\PP^3$, choose a point $P$ at random and look at $Z$ from $P$; that is, project $Z$ from $P$ to a plane $H\cong\PP^2$. The picture $\overline Z=\pi_P(Z)$ is a finite set of $|Z|$ points in the plane. Is $\overline Z$ the complete intersection of two plane curves?

For many degree pairs $a\le b$, a complete intersection in $\PP^2$ of type $(a,b)$ is special among sets of $ab$ points. For instance, if $ab\ge\binom{a+2}{2}$, then $ab$ general points of the plane lie on no curve of degree $a$. A general projection of four general points of $\PP^3$ gives a small example of a complete intersection of two conics. If $Z$ is already a complete intersection in a plane, projection from a center outside that plane gives a projectively equivalent configuration. The interesting question is therefore the following.

\begin{question}\label{q:main}
Which \emph{nondegenerate} finite sets $Z\subset\PP^n$ have the property that their projection from a general point to a hyperplane is a complete intersection?
\end{question}
Such sets are called \emph{geproci}, an acronym for ``GEneral PROjection is a Complete Intersection''. The question was raised by F.~Polizzi in a 2011 MathOverflow post \cite{Polizzi11} (see also \cite[Question~15]{CDFPGR18}), originally for sets of $d^2$ points and complete intersections of type $(d,d)$, and D.~Panov immediately pointed out the first family of examples, the \emph{grids} (\S\ref{subsec:grids}). Polizzi then asked whether nondegenerate examples which are not grids exist at all. There matters stood until 2018, when a working group at the Levico Terme conference on Lefschetz properties realized that the theory of \emph{unexpected hypersurfaces}, developed in \cite{CHMN18,HMNT21}, already contained such examples: the configurations of $12$ and $24$ points coming from the root systems $D_4$ and $F_4$; see the appendix to \cite{CM21}. Since then, the subject has grown quickly: a monograph-length study \cite{POLITUS-book}, classification results for small cases \cite{CDFFHIMSS25, POLITUS-class}, a combinatorial theory of skew lines \cite{POLITUS-skew}, the study of positive characteristic \cite{Ket24}, of finite groups attached to line configurations \cite{POLITUS-enum, Fav25,Ket25}, of higher-dimensional analogues \cite{POLITUS-P4,POLITUS-AS, FK26}, and of connections with quantum contextuality \cite{POLITUS-book,Fav26}.

The purpose of this paper is to give an accessible introduction to this circle of ideas, written for a reader with a first course in algebraic geometry. We do not attempt to be exhaustive. After recalling the basic examples in Section~\ref{sec:basics}, we follow four threads in which the author has been involved.

\begin{enumerate}[leftmargin=*,label=(\roman*)]
\item \emph{Concurrent lines in positive characteristic} (Section~\ref{sec:charp}). The simplest mechanism by which projection creates a complete intersection is arithmetic. In positive characteristic, using the Artin--Schreier polynomial $t^{N}-t$, which has $N$ roots but only two terms, the geproci property of point sets on \emph{concurrent} lines becomes an interpolation problem on the directions of the lines, i.e. on the points of $\PP^{n-1}$ obtained by projecting the lines from their common point, which can be solved completely in $\PP^3$; the same idea produces geproci sets in $\PP^n$ \emph{for every} $n\ge3$ \cite{POLITUS-AS}, whereas in characteristic zero no nondegenerate geproci set is known outside $\PP^3$. We also discuss Kettinger's examples coming from spreads of $\PP^3(\FF_q)$ \cite{Ket24}.
\item \emph{Skew lines and finite groups} (Sections~\ref{sec:skew} and \ref{sec:PGL2}). Almost all known geproci sets in characteristic zero lie on a union of pairwise skew lines. A configuration $\LL$ of skew lines in $\PP^3$ carries a natural groupoid, whose automorphism group $\GLL$ is a subgroup of $\PGL_2(K)$. Finite sets obtained as unions of groupoid orbits are geproci: they are either grids or half grids. Conversely, every half grid supported
on the lines of $\LL$ arises in this way. Describing the lines by $2\times 2$ matrices turns geometric questions into linear algebra, and leads to a realization problem: \emph{which finite subgroups of $\PGL_2(K)$ arise in this way?} We present the answers obtained in \cite{Fav25} (cyclic and elementary abelian groups, the polyhedral groups $A_4,S_4,A_5$, but no dihedral groups) and the higher-dimensional picture of~\cite{FK26}.
\item \emph{Reflection configurations} (Section~\ref{sec:refl}). Most exceptional geproci sets in characteristic zero ($D_4$, $F_4$, $H_4$, the Klein and the Penrose configurations) consist of the root lines of a finite unitary reflection group in dimension four. We describe the five primitive groups $G_{28},\dots,G_{32}$; four of them give geproci sets, while computations indicate that $G_{29}$ does not.
\item \emph{Kochen--Specker sets} (Section~\ref{sec:KS}). Several of the most famous finite configurations of rays used in proofs of the Kochen--Specker theorem in quantum mechanics (Peres' $24$ rays, the $60$ rays of the $600$-cell, the Penrose configuration) are geproci. We explain a projective mechanism, based on grids on a pair of quadrics dual with respect to the Euclidean polarity, which produces infinite families of Kochen--Specker sets and recovers $F_4$ and $H_4$ as its first ``collinear completions'' \cite{Fav26}, and we discuss what changes for the complex configurations of Klein and Penrose.
\end{enumerate}

\noindent The question in the title is not yet answered by a classification. Its interest lies in the different mechanisms that produce the same phenomenon: interpolation on concurrent lines, projectivities and finite groups associated with skew lines, and the exceptional symmetry of reflection configurations. The last of these leads to an especially unexpected connection with the orthogonality structures of quantum contextuality. Our guiding aim is to understand why these distinct geometries can give rise to complete intersections under general projection.

Section~\ref{sec:open} collects open problems; several of them are concrete enough to be attacked by a graduate student with a computer algebra system.

\subsection*{Conventions} Throughout, $K$ is an algebraically closed field of characteristic $p\ge 0$, unless otherwise stated, and $R=K[x_0,\dots,x_n]$ is the coordinate ring of $\PP^n=\PP^n_K$. For a finite set $Z\subset\PP^n$ we write $I(Z)\subset R$ for its homogeneous ideal and $[I(Z)]_d$ for its degree $d$ component. A property holds for a \emph{general} point if it holds on a nonempty Zariski open set. Unless stated otherwise, results quoted from the literature in characteristic zero are stated over $\CC$.

\section{Geproci sets: definitions and first examples}\label{sec:basics}

\noindent Although Question~\ref{q:main} is simple to state,  its answers are not confined to a single construction. We begin with configurations for which the two curves of the projected complete intersection are easy to see, and then encounter examples where the curves appear only after projection. This distinction will guide the rest of the paper.

\subsection{The definition}

\begin{definition}\label{def:geproci}
Let $Z\subset\PP^n$, $n\ge3$, be a finite reduced set of points, let $H\cong\PP^{n-1}$ be a hyperplane and let $\pi_P\colon\PP^n\dashrightarrow H$ be the projection from a point $P$. We say that $Z$ is \emph{geproci of type $(d_1,\dots,d_{n-1})$} if, for a general point $P\in\PP^n$, the set $\pi_P(Z)$ is a (reduced) complete intersection of hypersurfaces of degrees $d_1,\ldots, d_{n-1}$ in $H$. In $\PP^3$ we simply say that $Z$ is \emph{$(a,b)$-geproci}; we do not insist that $a\le b$ unless this is stated explicitly.
\end{definition}

Since $P$ is general, $\pi_P$ is injective on $Z$, so $|Z|=d_1\cdots d_{n-1}$. As explained above, a set contained in a hyperplane is geproci if and only if it is already a complete intersection in that hyperplane; such sets are called \emph{degenerate}, and from now on we are interested in nondegenerate sets.

The following elementary observation translates the definition into a statement about $Z$ itself. A \emph{cone} with vertex $P$ is a hypersurface which is a union of lines through $P$; cones of degree $d$ with vertex $P$ are in bijection, via $\pi_P$, with hypersurfaces of degree $d$ of $H$.

\begin{lemma}\label{lem:cones}
A finite set $Z\subset\PP^3$ is $(a,b)$-geproci if and only if, for a general point $P$, there are cones $S_a$, $S_b$ with vertex $P$, of degrees $a$ and $b$, without common components, whose intersection is exactly the union of the $ab=|Z|$ lines joining $P$ to the points of $Z$.
\end{lemma}

\begin{proof}
If $\pi_P(Z)=C_a\cap C_b$ for plane curves of degrees $a,b$, take $S_a=\overline{\pi_P^{-1}(C_a)}$ and $S_b=\overline{\pi_P^{-1}(C_b)}$. Conversely, the intersection of two such cones with $H$ is a pair of plane curves meeting exactly in $\pi_P(Z)$; since they meet in $ab$ distinct points, by B\'ezout's theorem the intersection is transverse, hence a reduced complete intersection.
\end{proof}

\subsection{Unexpected cones}\label{subsec:unexpected}
Lemma~\ref{lem:cones} shows that an $(a,b)$-geproci set lies on cones of degrees $a$ and $b$ with a \emph{general} vertex $P$, that is, on surfaces of degree $a$ (resp.\ $b$) having multiplicity $a$ (resp.\ $b$) at a general point. Asking a form of degree $d$ to have multiplicity $d$ at $P$ imposes $\binom{d+2}{3}$ conditions, so one would naively expect
\[
\dim[I(Z)\cap I(P)^d]_d \;=\; \max\Bigl\{0,\ \dim[I(Z)]_d-\binom{d+2}{3}\Bigr\}.
\]
When the left-hand side is strictly larger, one says that $Z$ admits an \emph{unexpected cone} of degree $d$; this is a special case of the notion of unexpected hypersurface introduced in \cite{CHMN18} (for plane curves) and \cite{HMNT21}. Unexpected cones were the route by which the first nontrivial geproci sets were found: Harbourne, Migliore, Nagel and Teitler \cite{HMNT21} showed that the $D_4$ and $F_4$ configurations admit unexpected cones, and in each case two of them, of degrees $a$ and $b$ with $ab=|Z|$, have no common component, which forces the geproci property. Conversely, Chiantini and Migliore proved that every $(a,b)$-grid with $3\le a\le b$ admits unexpected cones of degrees $a$ and $b$ \cite{CM21}, and many nontrivial geproci sets share this property \cite[Chapter~7]{POLITUS-book}.

In characteristic zero, via Macaulay duality, the dimension of $[I(Z)\cap I(P)^d]_t$ is governed by multiplication by powers of the linear form $\ell_P$ dual to $P$ on the artinian algebra $R/(\ell_{z}^{\,t}\mid z\in Z)$; this is how unexpected hypersurfaces are related to the Weak Lefschetz Property. In \cite{FM-WLP} the fact that general projections of grids are complete intersections is used to decide the Weak Lefschetz Property for algebras $R/(\ell_z^{\,d}\mid z\in Z)$ when $Z$ is a square grid, a family of ideals generated by powers of linear forms which are far from general.

\subsection{Grids}\label{subsec:grids}

\begin{definition}\label{def:grid}
Let $A=A_1\cup\dots\cup A_a$ and $B=B_1\cup\dots\cup B_b$ be unions of pairwise skew lines in $\PP^3$, with $a,b\ge1$, such that every $A_i$ meets every $B_j$ in one point. The set $Z=A\cap B$ of $ab$ points is an \emph{$(a,b)$-grid}.
\end{definition}
Grids with $\min\{a,b\}=1$ consist of collinear points, hence are degenerate; a grid is nondegenerate precisely when $a,b\ge2$. 
\begin{proposition}\label{prop:grids}
Every $(a,b)$-grid is $(a,b)$-geproci.
\end{proposition}

\begin{proof}
Let $P$ be general. The images $\pi_P(A)$ and $\pi_P(B)$ are unions of $a$ and $b$ lines in $H$, and no line of one family is mapped onto a line of the other. They meet in $ab$ points, which must be the images of the $ab$ points of $Z$; by B\'ezout the intersection is transverse.
\end{proof}

For $a,b\ge3$ the $a$ lines of $A$ determine a unique smooth quadric $Q$ containing them, and every line meeting three of them lies in the other ruling of $Q$. Hence an $(a,b)$-grid with $a,b\ge3$ is a ``rectangular'' set of points on a smooth quadric $Q\cong\PP^1\times\PP^1$, namely $S\times T$ with $|S|=a$, $|T|=b$. Extending work of Diaz and Giuffrida, it is shown in \cite[Proposition~3.1]{CM21} that two reduced curves of degrees $a,b\ge2$ in $\PP^3$, with nondegenerate union, can meet in $ab$ points only if they form a grid as above: grids are the only ``obvious'' examples coming from intersections of curves in space. Moreover, \cite{CM21} shows that in characteristic 0 every nondegenerate geproci set with fewer than $12$ points is a grid.

\begin{definition}\label{def:nontrivial}
A geproci set $Z\subset\PP^3$ is \emph{nontrivial} if it is nondegenerate and not a grid.  A nontrivial $(a,b)$-geproci set is an $[a,b]$-\emph{half grid} if it consists of $a$ points on each of $b$ pairwise skew lines. Equivalently, the union of the images of those lines can be taken as the degree-$b$ curve in the complete intersection defining $\pi_P(Z)$.
\end{definition}

\subsection{Root systems and other exceptional configurations}\label{subsec:root}
The first nontrivial examples are obtained by projectivizing finite root systems in $\RR^4$: a root $v\in\RR^4$ gives a point $[v]\in\PP^3$, and $v,-v$ give the same point.

\begin{example}[The $D_4$ configuration]\label{ex:D4}
The $24$ roots $\pm e_i\pm e_j$ of $D_4$ give the $12$ points
\[
[1:\pm1:0:0],\ [1:0:\pm1:0],\ [1:0:0:\pm1],\ [0:1:\pm1:0],\ [0:1:0:\pm1],\ [0:0:1:\pm1].
\]
This set contains exactly $16$ lines with three points, and it can be covered by four pairwise skew $3$-point lines. It is a $[3,4]$-half grid \cite{CM21,HMNT21}, and a proof is given in \cite[Chapter~3]{POLITUS-book}. A useful alternative description: $D_4$ is a $(3,3)$-grid together with three collinear points, the ``Brianchon points'' where triples of lines through two grid points meet; conversely, removing the three points on any $3$-point line of $D_4$ leaves a $(3,3)$-grid \cite[\S1.2]{POLITUS-book}.
\end{example}

\begin{example}[$F_4$, $H_4$ and others]\label{ex:F4H4}
The $48$ roots of $F_4$ give $24$ points in $\PP^3$, the union of two copies of $D_4$; this set is $(4,6)$-geproci. The $120$ roots of $H_4$ (the vertices of the $600$-cell) give $60$ points, which form a $(6,10)$-geproci set \cite{HMNT21,WZ22}. Pokora, Szemberg and Szpond showed that the $60$ points of the Klein configuration form a $(6,10)$-geproci set as well \cite{PSS20}, and a configuration of $40$ points originally considered by Zimba and Penrose in connection with quantum mechanics is $(5,8)$-geproci \cite[\S5.3]{POLITUS-book}.
\end{example}

\begin{theorem}[{\cite[Theorems~4.6 and 4.10, Proposition~4.8]{POLITUS-book}}]\label{thm:geography}
Over $\CC$, there is a nontrivial $(a,b)$-geproci set with $a\le b$ if and only if either $(a,b)=(3,4)$, or $a\ge4$. Moreover, every nontrivial $(3,b)$-geproci set has $b=4$ and it is projectively equivalent to $D_4$.
\end{theorem}

The existence part is constructive: in the \emph{standard construction} one starts from a suitable grid, adds a set of collinear points, and then removes some grid lines; $D_4$ and $F_4$ arise in this way from a $(3,3)$- and a $(4,4)$-grid. All the sets so obtained are half grids. In fact, in characteristic zero only three nontrivial geproci sets which are not half grids are known: $H_4$, the Penrose configuration, and a $(10,12)$-geproci set \cite{POLITUS-book}. Table~\ref{tab:examples} summarizes the examples mentioned so far.

\noindent The $(10,12)$-geproci set is constructed in \cite[Remark~8.2]{POLITUS-book} from products of explicit $4\times4$ matrices; it splits into $10$ disjoint copies of $D_4$, into $5$ disjoint copies of $F_4$, or into $2$ disjoint copies of $H_4$. It also has a useful geometric description, recorded here without proof. Take the $60$ rays of a $600$-cell, inscribed in a $120$-cell, together with the $60$ rays of the $600$-cell polar-dual to that $120$-cell. The resulting $120$ points split into two disjoint copies, $H_4$ and $H_4^\vee$, each decomposing into five copies of $D_4$. Pairing the corresponding dual $D_4$ configurations produces five copies of $F_4$, in analogy with $F_4=D_4\sqcup D_4^\vee$.

\begin{table}[ht]
\centering
\begin{tabular}{@{}lccl@{}}
\toprule
Configuration & $|Z|$ & type & remarks\\
\midrule
$(a,b)$-grid & $ab$ & $(a,b)$ & trivial; on a smooth quadric if $a,b\ge3$\\
$D_4$ & $12$ & $(3,4)$ & smallest nontrivial; unique $(3,b)$ \\
$F_4=D_4\sqcup D_4'$ & $24$ & $(4,6)$ & half grid\\
Penrose & $40$ & $(5,8)$ & not a half grid; arithmetically Gorenstein\\
$H_4$ & $60$ & $(6,10)$ & not a half grid; five $D_4$ configurations\\
$H_4\sqcup H_4^\vee$ & $120$ &  $(10,12)$ &not a half grid; five $F_4$ configurations\\
Klein & $60$ & $(6,10)$ & half grid \\
standard construction & $ab$ & $(a,b)$ & half grids for $(a,b)=(3,4)$ and $4\le a\le b$\\
\bottomrule
\end{tabular}
\medskip
\caption{Some geproci sets in $\PP^3_\CC$; see \cite{POLITUS-book} for details.}\label{tab:examples}
\end{table}

Half grids are thus the bulk of what is known in characteristic zero; Sections~\ref{sec:skew} and \ref{sec:PGL2} explain what makes a set of points on skew lines geproci. We begin, however, with points on \emph{concurrent} lines, where the mechanism is more transparent.

\section{Concurrent lines in positive characteristic}\label{sec:charp}

\noindent The first departure from grids is particularly striking: instead of two families of lines on a quadric, we start with lines through a common point. The complete-intersection property is no longer visible in space; it is created by projection and controlled by interpolation. Positive characteristic makes this possible in an especially transparent way, through polynomials with unexpectedly few nonzero coefficients.

Throughout this section $K$ is an algebraically closed field of characteristic $p>0$, and $N=p^e$ with $e\ge1$. We follow \cite{POLITUS-AS}, and at the end of the section we discuss Kettinger's examples from finite geometry~\cite{Ket24}.

\subsection{Artin--Schreier orbits on a line}\label{subsec:AS}
The finite field $\FF_N$ is contained in $K$, its elements satisfy $a^N=a$, and hence
\[
\prod_{a\in\FF_N}(t-a)=t^N-t.
\]
The polynomial on the right has $N$ distinct roots but only two nonzero terms. Substituting $t\mapsto (t-\beta)/\lambda$, with $\beta\in K$, $\lambda\in K^*$, and using that $(t-\beta)^N=t^N-\beta^N$, one finds
\begin{gather*}
\prod_{a\in\FF_N}\bigl(t-(\beta+\lambda a)\bigr)=(t-\beta)^N-\lambda^{N-1}(t-\beta)=t^N-\mu t+\nu,\\
\mu=\lambda^{N-1}\neq0,\qquad \nu=\lambda^{N-1}\beta-\beta^N .
\end{gather*}
So an affine copy $\beta+\lambda\FF_N$ of $\FF_N$ on a line is cut out by a polynomial with only \emph{two} non-leading coefficients: all intermediate binomial coefficients vanish in characteristic $p$. This sparseness, a manifestation of the classical Artin--Schreier phenomenon \cite{ArtinSchreier27}, is the source of everything that follows.

\begin{definition}[{\cite[Definition~2.1]{POLITUS-AS}}]\label{def:AS}
Let $L_1,\dots,L_q\subset\PP^n$ be distinct lines through a point $O$. An \emph{$\FF_N$-Artin--Schreier configuration} on them is a set $Z=B_1\cup\dots\cup B_q$, where $B_r\subset L_r\setminus\{O\}$ is, in an affine coordinate on $L_r\setminus\{O\}$, an affine copy $\beta_r+\lambda_r\FF_N$ ($\lambda_r\ne0$) of $\FF_N$. It consists of $qN$ points.
\end{definition}

The definition does not depend on the affine coordinate, because affine maps send affine copies of $\FF_N$ to affine copies of $\FF_N$. For the same reason the notion is stable under projection: the restriction of a projection $\pi_P$ to $L_r$ is a projectivity which sends $O$ to the common point $\pi_P(O)$ of the projected lines, hence is affine on $L_r\setminus\{O\}$. Therefore, if $P$ lies on none of the $L_r$ and the projected lines are distinct, $\pi_P(Z)$ is again an $\FF_N$-Artin--Schreier configuration \cite[Lemma~2.2]{POLITUS-AS}.

\subsection{Interpolation is the real problem}
Choose coordinates with $O=[1:0:\dots:0]$, and let $H=V(x_0)$. The line $L_r$ meets $H$ in a point $R_r=[0:v_r]$, and $L_r\setminus\{O\}=\{[t:v_r]\}$. In this coordinate, $B_r$ is the zero set of $t^N-\mu_rt+\nu_r$ with $\mu_r\neq0$. Let $S=K[x_1,\dots,x_n]$ and let
\[
\ev_d\colon S_d\to K^q,\qquad G\mapsto(G(v_1),\dots,G(v_q)),
\]
be the evaluation map at the \emph{direction set} $\Gamma=\{R_1,\dots,R_q\}$. A hypersurface of degree $N$ meeting each line in exactly $N$ points of $Z$ cannot contain any of the lines, so the following criterion is exactly what is needed.

\begin{proposition}[{\cite[Proposition~2.3]{POLITUS-AS}}]\label{prop:interp}
There is a hypersurface $V\subset\PP^n$ of degree $N$ with $V\cap L_r=B_r$ (scheme-theoretically) for every $r$ if and only if
\[
(\mu_1,\dots,\mu_q)\in\operatorname{Im}(\ev_{N-1})\qquad\text{and}\qquad(\nu_1,\dots,\nu_q)\in\operatorname{Im}(\ev_N).
\]
In this case $V$ contains none of the lines $L_r$.
\end{proposition}

\begin{proof}
If $M\in S_{N-1}$ and $Q\in S_N$ satisfy $M(v_r)=\mu_r$ and $Q(v_r)=\nu_r$, then
\[
F=x_0^N-x_0M+Q
\]
restricts on $L_r$ to $t^N-\mu_rt+\nu_r$, as required. Conversely, write a form of degree $N$ restricted to $L_r$ as $c_0t^N+c_1(v_r)t^{N-1}+\dots+c_N(v_r)$, with $c_i\in S_i$; the constant $c_0=F(O)$ is nonzero since $O\notin V$, and comparing with $t^N-\mu_rt+\nu_r$ forces $c_1(v_r)=\dots=c_{N-2}(v_r)=0$, $c_{N-1}(v_r)=-c_0\mu_r$ and $c_N(v_r)=c_0\nu_r$.
\end{proof}

The advantage is striking: instead of interpolating $qN$ points by a form of degree $N$, we only need to interpolate \emph{two vectors of coefficients} at the $q$ directions.

\subsection{The characterization in \texorpdfstring{$\PP^3$}{P3}}
When $n=3$, after a general projection the direction set is a set of $q$ distinct points of $\PP^1$, and the interpolation problem is governed by $q$ alone.

\begin{theorem}[{\cite[Theorem~3.4]{POLITUS-AS}}]\label{thm:ASP3}
Let $Z\subset\PP^3$ be an $\FF_N$-Artin--Schreier configuration on $q$ concurrent lines spanning $\PP^3$. Then $Z$ is $(q,N)$-geproci if and only if $q\le N$.
\end{theorem}

\begin{proof}[Proof of sufficiency, and idea of necessity]
Let $q\le N$ and let $P$ be general. Then $\pi_P(Z)$ is an Artin--Schreier configuration on $q$ concurrent lines of $\PP^2$, whose directions form $q$ distinct points of $\PP^1$. By Lagrange interpolation, $q$ distinct points of $\PP^1$ impose independent conditions on binary forms of degree $d$ as soon as $d\ge q-1$; hence $\ev_{N-1}$ and $\ev_N$ are surjective, and Proposition~\ref{prop:interp} gives a plane curve $F_P$ of degree $N$ cutting exactly $N$ points on each projected line. The union $G_P$ of the $q$ lines and $F_P$ have no common component and meet in the $qN$ points of $\pi_P(Z)$; by B\'ezout, $\pi_P(Z)=F_P\cap G_P$.

For the converse one uses that projection does not change the coefficients $\mu_r$ (this is where additivity of the Frobenius enters), so that  for a general center $P$ the interpolation condition of Proposition~\ref{prop:interp} must hold on any $N+1$ of the lines. Choose $N+1$ whose directions in $\PP^2$ are not all collinear, which is possible because the supporting lines span $\PP^3$. This turns into a polynomial identity $\sum_i\pm\mu_i\Phi_i(u)=0$ in the coordinates $u$ of the center, where each $\Phi_i$ is a product of $3\times3$ determinants $[u,v_j,v_k]$. A projective version of the Vandermonde argument \cite[Lemma~3.2]{POLITUS-AS} shows that the $\Phi_i$ are linearly independent, forcing $\mu_i=0$, a contradiction.
\end{proof}

\begin{example}\label{ex:ASchar2}
In characteristic $2$, with $N=4$, three (resp.\ four) concurrent non-coplanar lines with an affine copy of $\FF_4$ on each give a $(3,4)$- (resp.\ $(4,4)$-) geproci set of $12$ (resp.\ $16$) points. Compare with $D_4$ and with the two $(4,4)$-geproci half grids of \S\ref{sec:skew}: the numerical type is the same, but now the supporting lines are \emph{concurrent} rather than skew.
\end{example}

\subsection{Rigidity: is the Artin--Schreier structure forced?}
Theorem~\ref{thm:ASP3} assumes that the points on each line form an Artin--Schreier orbit. It is natural to ask how much of this structure is forced by the geproci property alone. Let $L_1,\dots,L_q\subset\PP^3$ be concurrent lines spanning $\PP^3$, let $B_i\subset L_i\setminus\{O\}$ consist of $N=p^e$ distinct points, and write the monic polynomial cutting out $B_i$ as
\[
f_i(t)=t^N+e_{1,i}t^{N-1}+\dots+e_{N-1,i}t+e_{N,i}.
\]
The proof of Proposition~\ref{prop:interp} works for arbitrary monic polynomials: a degree $N$ surface cuts out the prescribed points if and only if, for each $k$, the values $e_{k,1},\dots,e_{k,q}$ are interpolated by a form of degree $k$ at the directions. On $\PP^1$ this is automatic for $k\ge q-1$, and a genuine condition for $k\le q-2$.  With $O=[1:0:0:0]$ and $P=[1:u]$, write $v_i=\alpha_i u+w_i$ using a complement of $Ku$. The projection $[t:v_i]\mapsto[w_i+(\alpha_i-t)u]$ replaces $t$ by $t-\alpha_i$ when the projected common point is represented by $-u$. The identity $(t+\alpha)^N=t^N+\alpha^N$ shows that $e_{k,i}$ is unchanged once the coefficients at all earlier levels vanish. Applying the Vandermonde argument to $k+2$ directions at a time, chosen to include any specified direction and to span $\PP^2$, forces $e_{k,i}=0$ for $k\le q-2$.

\begin{proposition}[{\cite[Proposition~5.1]{POLITUS-AS}}]\label{prop:sparsity}
Assume $3\le q\le N$ and let $Z=B_1\cup\dots\cup B_q$. Then $Z$ is $(q,N)$-geproci if and only if $e_{k,i}=0$ for every $i=1,\dots,q$ and every $1\le k\le q-2$.
\end{proposition}

In the extremal case $q=N$ only the last two coefficients survive, $f_i(t)=t^N+e_{N-1,i}t+e_{N,i}$, with $e_{N-1,i}=f_i'\neq0$ because the roots are distinct. Writing $\mu_i=-e_{N-1,i}=\lambda_i^{N-1}$ and choosing a root $\beta_i$, one checks that $f_i(\beta_i+\lambda_ia)=\lambda_i^N(a^N-a)$, so the roots are exactly $\beta_i+\lambda_i\FF_N$.

\begin{corollary}[{\cite[Corollary~5.2]{POLITUS-AS}}]\label{cor:forced}
A set of $N$ points on each of $N$ concurrent lines spanning $\PP^3$ is $(N,N)$-geproci if and only if the points on each line form an $\FF_N$-Artin--Schreier orbit.
\end{corollary}

For $q<N$ the structure is \emph{not} forced: only the first $q-2$ coefficients must vanish, and this need not come from an additive group.

\begin{example}[{\cite[Example~5.3]{POLITUS-AS}}]\label{ex:nonadditive}
Let $\ch K=2$, $N=8$, $q=3$, and let $\alpha\in\FF_{16}$ with $\alpha^4+\alpha+1=0$. The set
\[
B=\{\alpha+\alpha^2,\,1+\alpha+\alpha^2,\,\alpha^2,\,1+\alpha^2,\,\alpha,\,1+\alpha,\,\alpha+\alpha^2+\alpha^3,\,1+\alpha+\alpha^2+\alpha^3\}
\]
has $8$ elements with sum $0$, so its monic polynomial has no $t^7$ term; but $B-(\alpha+\alpha^2)$ contains $\alpha$ and $\alpha^2$ and not $\alpha+\alpha^2$, so $B$ is not a translate of an additive subgroup. Placing $B$ on each of the three coordinate lines through $[1:0:0:0]$ gives, by Proposition~\ref{prop:sparsity}, a $(3,8)$-geproci set which is not an Artin--Schreier configuration.
\end{example}

\subsection{Beyond \texorpdfstring{$\PP^3$}{P\^{}3}: lifting}
In characteristic zero no nondegenerate geproci set in $\PP^n$, $n\ge4$, is known, and there are partial non-existence results; for instance, there is no $(2,2,2)$-geproci set in $\PP^4_\CC$ \cite[Theorem~8.32]{POLITUS-book}, so grids have no obvious analogue in $\PP^4$. The weaker notion of geprofi sets, whose general projection is a proper intersection of two varieties, is studied in \cite{POLITUS-P4}. In positive characteristic, Artin--Schreier configurations provide geproci sets in every dimension.

\begin{example}[{\cite[Example~2.8]{POLITUS-AS}}]\label{ex:P4}
Let $\ch K=3$ and, in $\PP^4$, let $L_i$ be the line through $O=[1:0:0:0:0]$ and the coordinate point $e_i$, $i=1,\dots,4$. The $12$ points $[j:e_i]$, $j\in\FF_3$, form a $(2,2,3)$-geproci set. Indeed, after a general projection to $\PP^3$ the four lines are concurrent and their directions are four general points of $\PP^2$, which are a complete intersection of two conics and impose independent conditions on conics; Proposition~\ref{prop:interp} supplies a cubic surface, and the three surfaces meet exactly in the $12$ projected points.
\end{example}

The general mechanism is a cone construction. Let $X\subset\PP^n$ be geproci of type $(d_1,\dots,d_{n-1})$. Embed $\PP^n$ as a hyperplane of $\PP^{n+1}$, take the cone over $X$ with vertex a point $O\notin\PP^n$, and place an $\FF_N$-Artin--Schreier orbit on each of its $|X|$ generators; call $Z$ the resulting set of $N|X|$ points. A general projection of $Z$ to $\PP^n$ is supported on a cone over a general projection $Y\subset\PP^{n-1}$ of $X$, which is a complete intersection of type $(d_1,\dots,d_{n-1})$; Proposition~\ref{prop:interp} adds one hypersurface of degree $N$ provided $\ev_{N-1}$ is surjective on $Y$. Note that $X$ itself need not be an Artin--Schreier configuration: four general points of $\PP^3$ form a $(2,2)$-geproci set, and lifting them recovers Example~\ref{ex:P4} \cite[Example~4.3]{POLITUS-AS}.

\begin{theorem}[{\cite[Theorem~4.2]{POLITUS-AS}}]\label{thm:lifting}
With the notation above, if the evaluation map on $Y$ is surjective in degree $N-1$, then $Z\subset\PP^{n+1}$ is geproci of type $(d_1,\dots,d_{n-1},N)$.
\end{theorem}

For a zero-dimensional complete intersection $\Gamma$ of type $(d_1,\dots,d_{n-1})$ the evaluation map is surjective in every degree $\ge\reg(S/I_\Gamma)=\sum_i(d_i-1)$, so it suffices to take $N=p^e$ large enough. Since the characteristic stays fixed while $e$ grows, the construction can be iterated.

\begin{theorem}[{\cite[Propositions~4.5, 4.6, Theorem~4.7]{POLITUS-AS}}]\label{thm:ASall}
Let $\ch K=p>0$. For every $n\ge3$ there are infinitely many geproci sets in $\PP^n_K$. 
\end{theorem}

The positive characteristic is used in an essential way: the construction needs finite additive subgroups of $K$ of arbitrarily large order, and the corresponding two-term polynomials $t^{p^e}-t$.

\subsection{Rational points and spreads}
Kettinger \cite{Ket24} found a second, quite different source of geproci sets in positive characteristic, coming from finite geometry; now the supporting lines are skew. A \emph{spread} of $\PP^3_{\FF_q}$, $q=p^e$, is a set of lines defined over $\FF_q$ such that every $\FF_q$-rational point lies on exactly one of them. Spreads exist: viewing $\FF_{q^2}^2$ as a $4$-dimensional $\FF_q$-vector space, the fibres of
\[
\PP^3(\FF_q)=\PP_{\FF_q}(\FF_{q^2}^{\,2})\longrightarrow\PP^1(\FF_{q^2})
\]
are $q^2+1$ pairwise skew lines, each with $q+1$ rational points; this is the finite-field analogue of the Hopf fibration $S^3\to S^2$ \cite{Ket24}. Since $|\PP^3(\FF_q)|=(q+1)(q^2+1)$, the following theorem says in particular that the rational points form a half grid on the lines of a spread.

\begin{theorem}[{\cite[Theorem~1]{Ket24}}]\label{thm:Ket}
The set $Z=\PP^3(\FF_q)$ of all $\FF_q$-rational points of $\PP^3_K$ is a $(q+1,q^2+1)$-geproci half grid.
\end{theorem}

\begin{proof}[Idea of proof]
For a point $X=[x_0:\dots:x_3]$ write $X^{(q)}=[x_0^q:\dots:x_3^q]$, and for a general point $P$ consider
\[
F(X)=\det\begin{pmatrix} P\\ P^{(q)}\\ X\\ X^{(q)}\end{pmatrix},
\]
a form of degree $q+1$ in $X$. It vanishes on $Z$, because $X^{(q)}=X$ for rational points. It is a cone with vertex $P$: replacing $X$ by $X+\lambda P$ changes the last two rows by $\lambda P$ and $\lambda^qP^{(q)}$ (the Frobenius is additive), which does not change the determinant. The union of the planes joining $P$ to the $q^2+1$ lines of a spread is a second cone, of degree $q^2+1$. One then checks that the first cone contains no rational line, so the two cones have no common component; by Lemma~\ref{lem:cones} we are done.
\end{proof}

The same degree $q+1$ cone works for the points lying on any partial spread of $s$ lines, which are therefore $(s,q+1)$-geproci. Removing subsets is also possible: if $Z$ is $(a,b)$-geproci and $Z'\subseteq Z$ is $(c,b)$-geproci, with the general projections of $Z$ and $Z'$ sharing the curve of degree $b$, then $Z\setminus Z'$ is $(a-c,b)$-geproci \cite[Lemma~4.5]{POLITUS-book}; the argument is a direct liaison in the plane and works in every characteristic. A \emph{maximal partial spread} of deficiency $d$ is a set of $q^2+1-d$ skew rational lines, $d>0$, which cannot be enlarged.

\begin{theorem}[{\cite[Theorem~2]{Ket24}}]\label{thm:Ketcomplement}
The complement in $\PP^3(\FF_q)$ of the points of a maximal partial spread of deficiency $d$ is a nontrivial $(q+1,d)$-geproci set. If $d>q+1$, it is not a half grid.
\end{theorem}

This gives a systematic source of geproci sets that are not half grids, something almost completely missing in characteristic zero. Some examples:
\begin{itemize}[leftmargin=*]
\item for $q=2$, the complement of any line in $\PP^3(\FF_2)$ is a $(3,4)$-geproci set of $12$ points with the same combinatorics as $D_4$ (by the liaison lemma above);
\item for $q=3$ there is, up to equivalence, a unique maximal partial spread, with $7$ lines; its complement is again a $(3,4)$-geproci set with the combinatorics of $D_4$;
\item for $q=7$, complements of maximal partial spreads of $45$ lines are $(5,8)$-geproci sets of $40$ points with the combinatorics of the Penrose configuration; some of them are arithmetically Gorenstein, while in characteristic zero the Penrose configuration is the only known nontrivial Gorenstein geproci set;
\item for every odd $q\ge7$, results of Heden on maximal partial spreads give deficiencies $d>q+1$, hence nontrivial geproci sets which are not half grids \cite[Example~3]{Ket24}.
\end{itemize}
Kettinger also considers schemes with infinitely near points, obtaining in characteristic $2$ nontrivial $(3,3)$- and $(2,3)$-geproci schemes; the mechanism there is that, in characteristic $2$, all tangent lines to a smooth conic pass through one point.

\section{Half grids and the groupoid of a configuration of skew lines}\label{sec:skew}

\noindent Concurrent lines lead to an arithmetic construction. We now turn to a different geometric mechanism, which also works in characteristic zero. Here the supporting lines are pairwise skew, and the key objects are the projectivities induced by their common transversals. The original question about complete intersections thus leads naturally to a question about the dynamics of projective maps.

\subsection{Transversals and the maps \texorpdfstring{$f_{ijk}$}{f\_ijk}}
Let $L_j,L_k\subset\PP^3$ be skew lines and let $p$ be a point on neither of them. The plane $\langle p,L_k\rangle$ does not contain $L_j$ (otherwise $L_j$ and $L_k$ would meet), so it meets $L_j$ in a single point $q$; the line $\overline{pq}$ lies in that plane, hence meets $L_k$. Any line through $p$ meeting $L_k$ lies in $\langle p,L_k\rangle$, so $\overline{pq}$ is the \emph{unique} line through $p$ meeting both $L_j$ and $L_k$.

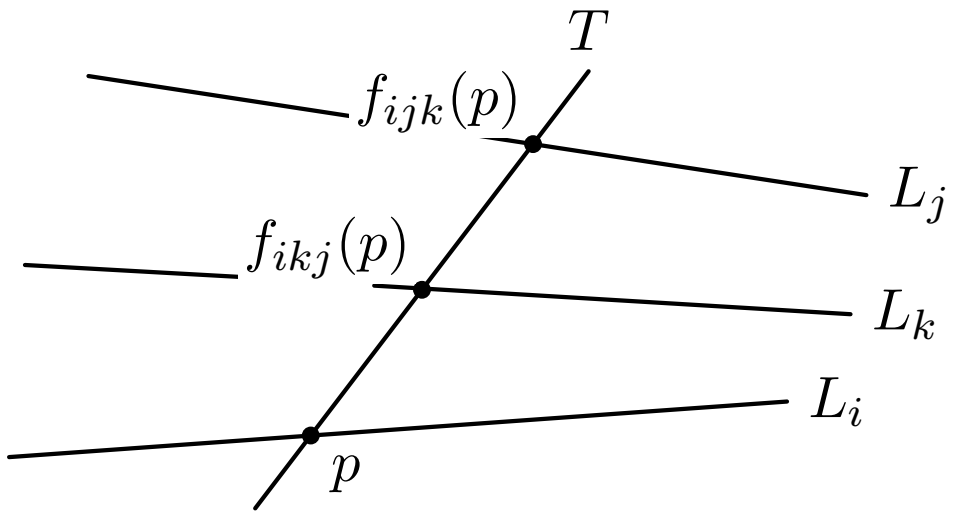
\begin{figure}[ht]
\centering
\begin{tikzpicture}[scale=1.05,line cap=round]
  \draw[thick] (-0.3,0) -- (4.6,0.35) node[right] {$L_i$};
  \draw[thick] (0.2,2.4) -- (5.1,1.65) node[right] {$L_j$};
  \draw[thick] (-0.2,1.21) -- (1.6,1.11);
  \draw[thick] (2.0,1.08) -- (5.0,0.9) node[right] {$L_k$};
  \coordinate (p) at (1.6,0.136);
  \coordinate (q) at (3.0,1.971);
  \coordinate (r) at ($ (p)!0.5!(q) $);
  \draw[black!70!black,thick] ($ (p)!-0.25!(q) $) -- ($ (p)!1.25!(q) $) node[above] {$T$};
  \fill (p) circle (1.6pt) node[below right] {$p$};
  \fill (q) circle (1.6pt) node[above left=1pt,fill=white,inner sep=1pt] {$f_{ijk}(p)$};
  \fill (r) circle (1.6pt) node[above left=1pt,fill=white,inner sep=1pt] {$f_{ikj}(p)$};
\end{tikzpicture}
\caption{Three pairwise skew lines (drawn schematically) and the unique transversal $T$ through $p\in L_i$ meeting $L_j$ and $L_k$.}\label{fig:fijk}
\end{figure}

Now let $\LL=\{L_1,\dots,L_s\}$, $s\ge3$, be pairwise skew lines. For distinct indices $i,j,k$ define
\[
f_{ijk}\colon L_i\longrightarrow L_j,\qquad f_{ijk}(p)=\langle p,L_k\rangle\cap L_j ,
\]
so that $f_{ijk}(p)$ is the point where the unique line through $p$ meeting $L_j$ and $L_k$ hits $L_j$ (see Figure~\ref{fig:fijk}). Each $f_{ijk}$ is an isomorphism of projective lines (a perspectivity with axis $L_k$), and $f_{jik}=f_{ijk}^{-1}$.

\begin{definition}[{\cite{POLITUS-skew}}]\label{def:groupoid}
The \emph{groupoid} $\CL$ of $\LL$ is the category whose objects are the lines $L_1,\dots,L_s$ and whose morphisms are the maps $f_{ijk}$ and all their composites. Since every morphism is invertible, the endomorphisms of a fixed line form a group
\[
G_i(\LL)=\Hom_{\CL}(L_i,L_i)\subseteq \Aut(L_i)\cong\PGL_2(K).
\]
Since $\CL$ is connected, these groups are all isomorphic; we write $\GLL$ and call it the \emph{group of $\LL$}. The \emph{orbit} $[p]_\LL$ of $p\in L_i$ is the set of images of $p$ under all morphisms with source $L_i$.
\end{definition}

The group $\GLL$ need not be finite, and it is finite if and only if every element has finite order \cite[Proposition~2.1.3]{POLITUS-skew}. If $\GLL$ is finite, every orbit is finite and meets each line of $\LL$ in the same number of points: for a general point $p$ this number is $|\GLL|$.

\subsection{Collinear completeness}
The orbits of $\CL$ can be recognized geometrically, without mentioning the maps $f_{ijk}$.

\begin{definition}[{\cite[Definition~2.1.10]{POLITUS-skew}}]\label{def:cc}
A nonempty set $Z\subseteq L_1\cup\dots\cup L_s$ is \emph{collinearly complete} with respect to $\LL$ if, whenever a line $T$ meets at least three lines of $\LL$ and contains a point of $Z$, all the points of $T\cap(L_1\cup\dots\cup L_s)$ belong to $Z$.
\end{definition}

By the uniqueness of transversals, $Z$ is collinearly complete if and only if it is closed under all the maps $f_{ijk}$, that is, if and only if it is a union of $\CL$-orbits. The key result connecting this combinatorial notion with projections is the following.

\begin{theorem}[{\cite[Theorem~3.0.3]{POLITUS-skew}}]\label{thm:cc-geproci}
Let $\LL$ be a set of $b\ge3$ pairwise skew lines in $\PP^3$ and let $Z\subset\bigcup\LL$ be a finite set with exactly $a$ points on each line of $\LL$. Then $Z$ is collinearly complete with respect to $\LL$ if and only if, for a general projection $\pi\colon\PP^3\dashrightarrow\PP^2$, the set $\pi(Z)$ is the complete intersection of $\pi(\bigcup\LL)$ (a union of $b$ lines) with a curve of degree $a$.
\end{theorem}

In particular, \emph{every finite union of orbits of $\CL$ is $(a,b)$-geproci}; if it is not a grid, it is a half grid, and every half grid on the lines of $\LL$ arises in this way. The study of half grids is thereby reduced to two questions about configurations of skew lines: \emph{when is $\GLL$ finite}, and \emph{what do its orbits look like}?

\begin{example}\label{ex:grid-orbit}
If the lines of $\LL$ lie in one ruling of a smooth quadric $Q$, then every transversal to three of them lies on $Q$ and meets all of them; the maps $f_{ijk}$ just slide along the other ruling, and $\GLL$ is trivial. An orbit then consists of one point on each line, all on a line of the other ruling, and finite unions of orbits are exactly grids. Half grids require lines that are \emph{not} on a common quadric.
\end{example}

\subsection{Some classification results}
Three skew lines have infinitely many common transversals (the other ruling of the quadric they span), but a configuration of $s\ge4$ skew lines has $0$, $1$ or $2$ common transversals  (unless all the lines lie in a ruling of a quadric, which gives the grid case): a fourth line not on the quadric meets it in at most two points. In \cite{POLITUS-skew} it is shown that $\GLL$ is abelian exactly when the lines have  at least two common transversals, or one transversal and a precise tangency condition (see also Corollary~\ref{cor:abelian} below); over a finite field, for a \emph{spread} $\LL$ (a set of skew lines covering all rational points of $\PP^3$), commutativity of $\GLL$ characterizes the classical ``Hopf'' spread. Using these tools:
\begin{itemize}[leftmargin=*]
\item in characteristic 0, up to projective equivalence there are exactly two $(4,4)$-geproci half grids, i.e.\ nontrivial geproci sets of $4$ points on each of $4$ skew lines \cite{POLITUS-class}: one is a general orbit of a configuration of four lines with $\GLL\cong C_4$, the other is the union of the $D_4$ configuration (a general orbit for $\GLL\cong C_3$) with the four points cut on the lines by one of their two common transversals (see Remark~\ref{rem:44} below);
\item if $Z$ is a $[4,n]$-half grid in characteristic zero and its supporting lines have two common transversals, then $n\le6$; such sets are contained in the standard construction, and those with no point on the transversals are contained in $F_4$ \cite{CDFFHIMSS25}.
\end{itemize}
Kettinger \cite{Ket25} computed the groups of the configurations of lines spanned by $D_4$, by the Penrose configuration and by the Klein configuration. The thesis of Ganger \cite{Ganger} studies these groupoids in the presence of spreads and transversals, also in higher dimension.

\section{A matrix model and finite subgroups of \texorpdfstring{$\PGL_2(K)$}{PGL2(K)}}\label{sec:PGL2}

\noindent The groupoid construction does more than produce examples: it suggests a new classification problem. Which finite groups can actually arise from a configuration of skew lines? This is not a detour from the geproci question. Finite groupoid orbits provide the points of half grids, so understanding the possible groups helps explain both the abundance and the restrictions of these configurations. Matrices make this passage from incidence geometry to group theory explicit.

In this section we follow \cite{Fav25}. The idea is to describe skew lines by $2\times2$ matrices, so that the maps $f_{ijk}$ and the group $\GLL$ become explicit products of matrices.

\subsection{Skew lines as matrices}
Write $K^4=K^2\oplus K^2$ and points of $\PP^3$ as $[v:u]$ with $v,u\in K^2$. Fix the two skew lines
\[
L_0=\PP(K^2\oplus0)=\{z=w=0\},\qquad L_\infty=\PP(0\oplus K^2)=\{x=y=0\}.
\]
A line skew to both $L_0$ and $L_\infty$ is the projectivization of a $2$-dimensional subspace meeting neither summand, i.e.\ the graph of an isomorphism $K^2\to K^2$. Hence such lines correspond bijectively to matrices $M\in\GL_2(K)$:
\[
L_M=\{[v:Mv]\ :\ v\in K^2\setminus\{0\}\},\qquad\text{i.e.}\quad L_M:\ \begin{pmatrix} z\\ w\end{pmatrix}=M\begin{pmatrix} x\\ y\end{pmatrix}.
\]
We set $L_1=L_I$, and for uniformity of notation $M_0=0$ (the zero matrix) for $L_0$. Since $\PGL_4(K)$ acts transitively on triples of pairwise skew lines, \emph{every} configuration of at least three skew lines can be normalized as $\LL=\{L_\infty,L_0,L_1,L_{M_2},\dots,L_{M_r}\}$; we write $L_i=L_{M_i}$.

\begin{lemma}\label{lem:skew}
For $M,N\in\GL_2(K)$, the lines $L_M$ and $L_N$ are skew if and only if $M-N$ is invertible. In particular $L_M$ is skew to $L_1$ if and only if $1$ is not an eigenvalue of $M$.
\end{lemma}

\begin{proof}
A common point is $[v:Mv]=[v:Nv]$ with $v\ne0$, that is, $(M-N)v=0$.
\end{proof}

\begin{lemma}[{\cite[Lemma~2.5]{Fav25}}]\label{lem:Fijk}
In the coordinates $L_i\cong\PP(K^2)$, $[v:M_iv]\mapsto[v]$ (and $L_\infty\cong \PP(K^2)$, $[0:u]\mapsto[u]$), the map $f_{ijk}$ is represented, for distinct $i,j,k\in\{0,1,\dots,r\}$, by
\[
F_{ijk}=\bigl[(M_j-M_k)^{-1}(M_i-M_k)\bigr]\in\PGL_2(K),
\]
while $F_{ij\infty}=[I]$, $F_{i\infty k}=[M_i-M_k]$ and $F_{\infty jk}=[(M_j-M_k)^{-1}]$.
\end{lemma}

\begin{proof}
We check the first formula; the others are similar. The plane spanned by $[v:M_iv]$ and $L_k$ consists of the points $[\lambda v+w:\lambda M_iv+M_kw]$. A point $[u:M_ju]$ of $L_j$ lies on it for $\lambda=1$ (we cannot have $\lambda=0$, as $L_j\cap L_k=\emptyset$), so $u=v+w$ and $M_ju=M_iv+M_kw$. Eliminating $w=u-v$ gives $(M_j-M_k)u=(M_i-M_k)v$, and $M_j-M_k$ is invertible by Lemma~\ref{lem:skew}.
\end{proof}

The group $\GLL$ is generated by the closed composites of length two and three, $f_{jih}\circ f_{ijk}$ and $f_{kic}\circ f_{jkb}\circ f_{ija}$ \cite[Proposition~2.1.3]{POLITUS-skew}. By Lemma~\ref{lem:Fijk}, each of these is a product of classes $[M_a-M_b]^{\pm1}$; conversely, using the line $L_\infty$ one produces each such class as a closed composite; for instance, $F_{1\infty i}F_{\infty10}=[I-M_i]$. This yields a very useful description of $\GLL$.

\begin{theorem}[{\cite[Corollary~2.7]{Fav25}}]\label{thm:generators}
For a normalized configuration $\LL=\{L_\infty,L_0,L_1,\dots,L_r\}$  of skew lines,
\[
\GLL=\bigl\langle\, [M_i-M_j]\ :\ 0\le i\ne j\le r\,\bigr\rangle\subseteq\PGL_2(K),
\]
where $M_0=0$ and $M_1=I$. In particular, if $\GLL$ is finite then, for all $i\ne j$, the ratio of the two eigenvalues of $M_i-M_j$ is a root of unity.
\end{theorem}

Transversals also have a transparent meaning. Indeed, a line meeting $L_0$, $L_\infty$ and $L_1$ has the form $\PP(\langle(v,0),(0,v)\rangle)$, and it meets $L_i$ exactly when $v$ is an eigenvector of $M_i$. Hence:

\begin{lemma}[{\cite[Lemma~2.3, Corollary~2.4]{Fav25}}]\label{lem:transversals}
The common transversals of a normalized configuration correspond to the common eigenvectors (up to scalars) of $M_2,\dots,M_r$. For two matrices, a common eigenvector exists if and only if $\det(M_2M_3-M_3M_2)=0$.
\end{lemma}

Finally, if $\GLL$ is finite, the orbit--stabilizer theorem shows that the orbit of $p\in L$ has $|\GLL|/|\mathrm{Stab}(p)|$ points on each line; the orbit of a general point has exactly $|\GLL|$ points on each line, and the smaller orbits come from points represented by eigenvectors of nontrivial elements of $\GLL$.

\subsection{Finite subgroups of \texorpdfstring{$\PGL_2(K)$}{PGL2(K)}}
Since $\GLL$ acts faithfully on a line, the question becomes: \emph{which finite subgroups of $\PGL_2(K)$ are groups of configurations of skew lines?} Recall the classical answer to the ambient question, going back to Klein in characteristic zero and to Dickson in positive characteristic; see \cite{Beauville10,Faber23}. If $p=0$, or more generally $p\nmid|G|$, a finite subgroup $G\subset\PGL_2(K)$ is isomorphic to one of
\[
C_n,\qquad D_n,\qquad A_4,\qquad S_4,\qquad A_5 .
\]
If $p\mid |G|$ one has in addition the affine groups $C_p^m\rtimes C_n$ (acting by $t\mapsto \alpha t+\beta$), the groups $\PSL_2(\FF_q)$, $\PGL_2(\FF_q)$, $q=p^e$, the dihedral groups of order $2n$ with $n$ odd when $p=2$, and $A_5$ when $p=3$ \cite{Faber23}.

\subsection{The abelian case}
Two classes $[A],[B]\in\PGL_2(K)$ commute if and only if $AB=\pm BA$. The case $AB=BA$ occurs if and only if $A,B$ are simultaneously diagonalizable, or both are non-diagonalizable with the same eigenline, or one of them is scalar. Combining this with Theorem~\ref{thm:generators} and Lemma~\ref{lem:transversals} one obtains the following.

\begin{corollary}[{\cite[Corollaries~3.3, 3.4]{Fav25}, cf.\ \cite{POLITUS-skew}}]\label{cor:abelian}
$\GLL$ is abelian if and only if the matrices $M_i$ commute pairwise. Geometrically, this happens if and only if $\LL$ has at least two common transversals, or a single transversal and the lines satisfy a tangency condition with respect to the quadric $xw-yz=0$ (see \cite[Corollary~3.3]{Fav25} for the precise statement). If $\ch K=0$ and $\GLL$ is finite and abelian, then $\LL$ has at least two common transversals.
\end{corollary}

When $\LL$ has two transversals, all $M_i$ can be taken diagonal, $M_i=\mathrm{diag}(a_i,d_i)$, and then every class $[M_i-M_j]$ acts on the affine coordinate $t$ of $\PP^1$ by multiplication by $(a_i-a_j)/(d_i-d_j)$.

\begin{proposition}[{\cite[Theorem~3.7]{Fav25}}]\label{prop:cyclic}
If $M_i=\mathrm{diag}(a_i,d_i)$ for all $i$ (with $a_0=d_0=0$, $a_1=d_1=1$, and $a_i\ne a_j$, $d_i\ne d_j$ for $i\ne j$), then $\GLL$ is isomorphic to the subgroup of $K^*$ generated by the ratios $(a_i-a_j)/(d_i-d_j)$. It is finite if and only if all these ratios are roots of unity, and then it is cyclic of order the least common multiple of their orders.
\end{proposition}

\begin{example}[The standard construction]\label{ex:standard}
Let $n\ge3$, assume $\ch K\nmid 2n$, let $\varepsilon$ be a primitive $n$-th root of unity and take the $n+2$ lines corresponding to $M_0=0$, $L_\infty$, and $M_{j+1}=\mathrm{diag}(\varepsilon^{j},\varepsilon^{-j})$, $j=0,\dots,n-1$. The $n$ lines $L_{M_{j+1}}$ lie in one ruling of the smooth quadric $xy=zw$, while $L_0$ and $L_\infty$ do not. Since
\[
\frac{\varepsilon^{i}-\varepsilon^{j}}{\varepsilon^{-i}-\varepsilon^{-j}}=-\varepsilon^{i+j},
\]
 Proposition~\ref{prop:cyclic} gives $\GLL\cong C_m$ with $m=\mathrm{lcm}(2,n)$ \cite[Proposition~3.11]{Fav25}. This makes transparent, in group-theoretic terms, the asymmetry between $n$ odd and $n$ even in the standard construction \cite[Remark~3.12]{Fav25}.
\end{example}

The smallest nontrivial cyclic group can be completely understood, and it already shows a dependence on the characteristic.

\begin{proposition}[{\cite[Proposition~3.19]{Fav25}}]\label{prop:C3}
Let $\LL=\{L_\infty,L_0,L_1,L_{M}\}$ be four skew lines. Then $\GLL\cong C_3$ if and only if $M$ is non-scalar and $\tr M=\det M=1$.
\end{proposition}

\begin{proof}
By Theorem~\ref{thm:generators}, $\GLL=\langle[M],[M-I]\rangle$. If $M$ is non-scalar and $\tr M=\det M=1$, Cayley--Hamilton gives $M^2-M+I=0$, so $M-I=M^2$ and $M^3=-I$; since $[M]\neq 1$, it has order $3$, and $[M-I]=[M]^{-1}$. Conversely, if $\GLL\cong C_3$ then $M$ is not scalar, $[M]$ has order $3$ and $[M-I]\neq[M]$, so $[M-I]=[M]^2$, i.e.\ $\lambda M^2-M+I=0$ for some $\lambda\neq0$. As $M$ is not scalar, its characteristic polynomial is $x^2-\lambda^{-1}x+\lambda^{-1}$. Reducing $M^3$ with this relation, $M^3=(\lambda^{-2}-\lambda^{-1})M-\lambda^{-2}I$, and since $M^3$ must be scalar we get $\lambda=1$.
\end{proof}

\begin{example}[$D_4$ as an orbit]\label{ex:D4orbit}
Take $M=\begin{pmatrix}0&-1\\1&1\end{pmatrix}$, so $\tr M=\det M=1$ and $M-I$ is invertible. The four lines $L_\infty,L_0,L_1,L_M$ have two common transversals (the eigenlines of $M$), and the orbit of a point outside them consists of $3$ points on each line. These $12$ points form a $D_4$ configuration \cite[Remark~3.23]{Fav25}. 

The proof of Proposition~\ref{prop:C3} also shows that a fifth line can be added to $\LL$ keeping $\GLL\cong C_3$ only if $M_3=I-M$ and $M-M_3=2M-I$ represents an element of $\langle[M]\rangle$, which happens only in characteristic~$2$. So a configuration with group $C_3$ has at most four lines if $p\neq2$, and at most five in characteristic $2$, where  $M=\left(\begin{smallmatrix}0&1\\1&1\end{smallmatrix}\right)$, and the fifth line corresponds to $M^2=I+M=\left(\begin{smallmatrix}1&1\\1&0\end{smallmatrix}\right)$. For a suitable point, the corresponding orbit is a $(3,5)$-geproci set supported on five skew lines \cite[Example~3.22]{Fav25}, \cite{KetThesis}; by Theorem~\ref{thm:geography}, no nontrivial $(3,5)$-geproci set exists over $\CC$.
\end{example}

\begin{remark}\label{rem:44}
The group point of view explains the two $(4,4)$-half grids of \S\ref{sec:skew}. For four normalized lines $\GLL=\langle[M],[M-I]\rangle$ is abelian, so by Corollary~\ref{cor:abelian}, if it is finite and $\ch K=0$, it is cyclic and $M=\mathrm{diag}(a,d)$. A nontrivial diagonal element fixes only the two points on the transversals, so every orbit has either $|\GLL|$ points or one point on each line. Four points per line therefore require either $|\GLL|=4$ and a general orbit, or $|\GLL|=3$ and a general orbit together with the points of one transversal. The case $|\GLL|=2$ cannot occur, since $a/d$ and $(a-1)/(d-1)$ cannot both lie in $\{\pm1\}$ unless $M=I$, and $|\GLL|=1$ gives grids. For $\GLL\cong C_4$ one may take $M=\mathrm{diag}(i,-i)$: these are four of the six lines of Example~\ref{ex:standard} with $n=4$, so the corresponding half grid is contained in $F_4$.
\end{remark}

In positive characteristic, non-semisimple matrices also give finite groups. Let $p=\ch K>0$. If $M=\left(\begin{smallmatrix}a&b\\0&a\end{smallmatrix}\right)$ with $a\notin\{0,1\}$ and $b\neq0$, then $[M]$ and $[M-I]$ act on $t=x/y$ as the translations $t\mapsto t+b/a$ and $t\mapsto t+b/(a-1)$, which have order $p$.
If $a\in\FF_p\setminus\{0,1\}$, these translations generate $C_p$. Thus cyclic groups of order $p$ also occur for every $p>2$. If $a\notin\FF_p$, these two translations are $\FF_p$-independent and $\GLL\cong C_p\times C_p$ \cite[Proposition~3.9]{Fav25}; adding suitable further lines of the same shape, one realizes every elementary abelian group $C_p^m$ of order greater than two as a group of translations.

The group $C_2$ cannot occur as an associated group, in any characteristic.
Indeed, if $\GLL\cong C_2$, some defining matrix $M$ must be non-scalar. Both $[M]$ and $[M-I]$ are then nontrivial, so these classes must coincide. Thus $M-I=\lambda M$ for some $\lambda$, hence $(1-\lambda)M=I$ and $M$ is scalar, a contradiction.

\subsection{The non-abelian case}
A non-abelian group needs at least five lines, since four normalized lines give $\GLL=\langle[M_2],[M_2-I]\rangle$, which is abelian. The first striking result is a non-existence statement.

\begin{theorem}[{\cite[Theorem~4.3]{Fav25}}]\label{thm:nodihedral}
If $n\ge3$ and $\ch K\nmid n$, the dihedral group $D_n$ is not the group of any configuration of skew lines in $\PP^3_K$.
\end{theorem}

\begin{proof}[Sketch of proof]
Suppose $\GLL\cong D_n=\langle r,s\rangle$. As $p\nmid n$, the rotation $r$ is semisimple; after a change of basis of $K^2$ (applied to all $M_i$, which preserves $M_0=0$ and $M_1=I$) it is diagonal, and the relation $srs^{-1}=r^{-1}\neq r$ forces the reflection $s$ to swap the two eigenlines of $r$, i.e.\ to be anti-diagonal. Thus every element of $\GLL$ is represented by a diagonal or an anti-diagonal matrix. By Theorem~\ref{thm:generators}, this applies to $[M_i]=[M_i-M_0]$ and to $[I-M_i]=[M_1-M_i]$. If $M_i$ were anti-diagonal, $I-M_i$ would be neither diagonal nor anti-diagonal; so all $M_i$ are diagonal, and then $\GLL$ is abelian, a contradiction.
\end{proof}

In characteristic $p$ there are also \emph{modular} dihedral groups: $t\mapsto t+1$ and $t\mapsto -t$ generate a copy of $D_p$. Since an element of $\PGL_2(K)$ whose order is divisible by $p$ is unipotent, hence of order exactly $p$, a dihedral group $D_n$ with $p\mid n$ has $n=p$. These groups do not occur either.

\begin{proposition}\label{prop:nomodulardihedral}
Let $p=\ch K$ be odd. Then $D_p$ is not the group of any configuration of skew lines in $\PP^3_K$. Consequently, no dihedral group $D_n$, $n\ge3$, is the group of a configuration of skew lines, in any characteristic.
\end{proposition}

\begin{proof}
Suppose $\GLL\cong D_p$. Its subgroup of order $p$ is unipotent, so after a change of basis of $K^2$ (applied to all $M_i$, which preserves $M_0=0$ and $M_1=I$) and a rescaling we may assume $\GLL=\{t\mapsto \pm t+b : b\in\FF_p\}$. 

Let $i\ge2$. By Theorem~\ref{thm:generators}, both $[M_i]$ and $[M_i-I]$ lie in $\GLL$, so each acts on $t=x/y$ as $t\mapsto\alpha t+\beta$ with $\alpha=\pm1$; for an upper triangular matrix $\left(\begin{smallmatrix}x&y\\0&z\end{smallmatrix}\right)$ one has $\alpha=x/z$. If $\alpha=-1$ for $[M_i]$, then $M_i=c\left(\begin{smallmatrix}-1&b\\0&1\end{smallmatrix}\right)$ for some $c\in K^*$, with $c\neq1$ since $M_i-I$ is invertible, and $M_i-I=\left(\begin{smallmatrix}-c-1&cb\\0&c-1\end{smallmatrix}\right)$ gives $\alpha=(-c-1)/(c-1)$. But $\alpha=1$ forces $2c=0$ and $\alpha=-1$ forces $2=0$, both impossible since $p$ is odd. Hence every $[M_i]$ is a translation, i.e.\ $M_i$ is a scalar multiple of $\left(\begin{smallmatrix}1&b_i\\0&1\end{smallmatrix}\right)$.

Then all $M_i$, and all differences $M_i-M_j$, are upper triangular with equal diagonal entries, so every generator $[M_i-M_j]$ is a translation and $\GLL$ is abelian, a contradiction. The last statement follows from Theorem~\ref{thm:nodihedral}: if $p\nmid n$ we are done, and if $p\mid n$ then $n=p$, with $p$ odd because $n\ge3$.
\end{proof}

On the other hand, the three polyhedral groups do occur.

\begin{example}[{\cite[Examples~4.5--4.7]{Fav25}}]\label{ex:polyhedral}
Work over $\CC$ and consider the five lines $L_\infty$, $L_0$, $L_1$, $L_{M_2}$, $L_{M_3}$.
\begin{enumerate}[leftmargin=*]
\item ($A_4$) Let $\varepsilon$ be a primitive sixth root of unity, $a\in\CC^*$, and
$M_2=\left(\begin{smallmatrix}\varepsilon&a\\0&\varepsilon^{-1}\end{smallmatrix}\right)$, $M_3=\left(\begin{smallmatrix}\varepsilon&0\\a^{-1}&\varepsilon^{-1}\end{smallmatrix}\right)$. Then $\det[M_2,M_3]\neq0$, so the lines have no common transversal, and $\GLL\cong A_4$. The orbit of a general point has $60$ points ($12$ on each line); the special orbits have $30$ points and (two of them) $20$ points, and on $L_\infty$ each $20$-point orbit cuts an equianharmonic quadruple of $\PP^1$.
\item ($S_4$) With $M_2=\frac12\left(\begin{smallmatrix}1+i&1+i\\-1+i&1-i\end{smallmatrix}\right)$ and $M_3=\left(\begin{smallmatrix}0&1\\-1&0\end{smallmatrix}\right)$ one gets $\GLL\cong S_4$, with orbits of $120$, $60$, $40$ and $30$ points.
\item ($A_5$) With the same $M_2$ and $M_3=\frac12\left(\begin{smallmatrix}\varphi+\varphi^{-1}i&1\\-1&\varphi-\varphi^{-1}i\end{smallmatrix}\right)$, $\varphi=\frac{1+\sqrt5}{2}$, one gets $\GLL\cong A_5$, with general orbits of $300$ points and special orbits of $150$, $100$ and $60$ points.
\end{enumerate}
By Theorem~\ref{thm:cc-geproci}, every orbit, and every finite union of orbits, is a $(5,s)$-geproci set, where $s$ is the number of its points on each line. For example, a general $A_4$-orbit is a $(5,12)$-geproci half grid of $60$ points, and the $20$-point orbit is a $(4,5)$-geproci set supported on the five lines. Since the five lines have no common transversal, these half grids are of a genuinely different nature from those of the standard construction, which all have two transversals.
\end{example}

\begin{example}[{\cite[Example~4.8]{Fav25}}]\label{ex:affine}
Let $p>3$ and let $a$ be a generator of $\FF_p^*$. With $M_2=\left(\begin{smallmatrix}-1&1\\0&-1\end{smallmatrix}\right)$ and $M_3=\mathrm{diag}(a,a^{-1})$, the classes $[M_2]$, $[M_3]$ and $[M_3-M_2]$ act as $t\mapsto t-1$, $t\mapsto a^2t$ and $t\mapsto at-a/(a+1)$. Since all matrices involved are upper triangular, every generator acts as $t\mapsto\alpha t+\beta$ with $\alpha\in\FF_p^*$, $\beta\in\FF_p$, and $\GLL$ is the full affine group $C_p\rtimes C_{p-1}$, of order $p(p-1)$.
\end{example}

\begin{table}[ht]
\centering\footnotesize\setlength{\tabcolsep}{4pt}
\begin{tabular}{@{}lll@{}}
\toprule
Finite subgroup of $\PGL_2(K)$ & realized as $\GLL$? & reference\\
\midrule
$C_n$, $n\ge3$, $p=0$ or $p\nmid n$
& yes (two transversals, diagonal $M_i$)
& Prop.~\ref{prop:cyclic}, Ex.~\ref{ex:standard}\\
$C_p^m$, $m\ge1$, $p^m>2$ ($p=\ch K>0$)
& yes (translations)
& \cite[Prop.~3.9, Rem.~3.10]{Fav25}\\
$D_n$, $n\ge3$ & no & Thm.~\ref{thm:nodihedral}, Prop.~\ref{prop:nomodulardihedral}\\
$A_4$, $S_4$, $A_5$ ($K=\CC$) & yes (five lines, no transversal) & Ex.~\ref{ex:polyhedral}\\
$C_p\rtimes C_{p-1}$, $p>3$ & yes & Ex.~\ref{ex:affine}\\
$\PSL_2(\FF_q)$, $\PGL_2(\FF_q)$, $q$ large & some $q=p$, by reduction & \cite{FM26}, Prob.~\ref{prob:realization}\\
\bottomrule
\end{tabular}
\medskip
\caption{The realization problem for groups of configurations of skew lines \cite{Fav25}.}\label{tab:groups}
\end{table}

Note that $A_4\cong\PSL_2(\FF_3)$, $S_4\cong\PGL_2(\FF_3)$ and $A_5\cong\PSL_2(\FF_4)$, so the polyhedral examples can also be read as the first groups of Lie type appearing in this geometry.

Larger groups of Lie type arise by reduction modulo $p$. In \cite{FM26} the sets of six pairwise skew lines on the Fermat cubic surface $x_0^3+x_1^3+x_2^3+x_3^3=0$ are studied; they form two orbits, of sizes $18$ and $54$, under the automorphism group of the surface. Representatives $\LL_{18}$, $\LL_{54}$ are defined over $K=\QQ(\omega)$, $\omega^2+\omega+1=0$, and their groups $\Gamma_{18},\Gamma_{54}\subset\PGL_2(K)$ are infinite. If $p\equiv1\pmod3$, then $\omega^2+\omega+1$ has a root in $\FF_p$, and the reduced lines are still pairwise skew: for $p\neq3$ the reduced Fermat cubic is smooth, its $27$ lines are the reductions of the original ones, each meets exactly $10$ others, and incidence is preserved by reduction, so no skew pair can become incident. Equivalently, the determinants $\det(M_i-M_j)$ do not vanish modulo $p$. Since $\GLL=\langle[M_i-M_j]\rangle$ is generated by these matrices, the group of the reduced configuration is the image of $\Gamma_{18}$ or $\Gamma_{54}$ in $\PGL_2(\FF_p)$. For $p\in\{7,13,19,31,37,43\}$ this image is always $\PSL_2(\FF_p)$ or $\PGL_2(\FF_p)$ \cite[\S7]{FM26}.

Which of the two occurs is decided by a simple invariant. Since $\det(\lambda M)=\lambda^2\det M$, the determinant induces a well-defined homomorphism
\[
\delta_K\colon \PGL_2(K)\longrightarrow K^*/(K^*)^2,\qquad [M]\longmapsto \det M\cdot (K^*)^2,
\]
the \emph{determinant square-class character}. Over an algebraically closed field it is trivial. Over a finite field $\FF_q$, $q$ odd, the target is $\FF_q^*/(\FF_q^*)^2\cong\ZZ/2$ and the kernel is exactly $\PSL_2(\FF_q)$: a class $[M]\in\PGL_2(\FF_q)$ lies in $\PSL_2(\FF_q)$ if and only if $\det M$ is a square. Over $K=\QQ(\omega)$ the group $K^*/(K^*)^2$ is an infinite elementary abelian $2$-group, and $\delta_K(\GLL)$ is the finite subgroup generated by the square classes of the $\det(M_i-M_j)$. It turns out that $\delta_K(\Gamma_{18})\cong\ZZ/2$ while $\delta_K(\Gamma_{54})\cong(\ZZ/2)^2$ \cite[Theorem~6.2]{FM26}. Reducing modulo $p$, the image of a group lies in $\PSL_2(\FF_p)$ exactly when all these square classes become squares in $\FF_p$. For $p=13$ this happens for $\Gamma_{18}$ but not for $\Gamma_{54}$, which reduce to $\PSL_2(\FF_{13})$ and $\PGL_2(\FF_{13})$ respectively. Thus an arithmetic invariant, invisible over $\CC$, separates two configurations which are geometrically very similar, and it predicts which finite group appears after reduction. Whether $\Gamma_{18}$ and $\Gamma_{54}$ are abstractly isomorphic is open \cite[\S7.3, Question~8.1]{FM26}.

A complementary point of view is taken in \cite{POLITUS-enum}: given a finite nontrivial subgroup $G\subset\PGL_2(\overline K)\cong\Aut(L_\infty)$, one studies \emph{all} normalized configurations $\LL\supseteq\{L_\infty,L_0,L_1\}$ with $\GLL=G$. It is shown there that all of them are contained in a unique minimal finite set of lines $\mathcal M_G$, with $|\mathcal M_G|\le(|G|-2)(|G|-1)^2+2$ \cite[Theorem~3.2]{POLITUS-enum}. This carries the classical problem of classifying spreads over finite fields to arbitrary fields by restricting to lines with a prescribed finite group.

\subsection{Skew \texorpdfstring{$n$}{n}-planes in \texorpdfstring{$\PP^{2n+1}$}{P\^{}(2n+1)}}\label{subsec:nplanes}
Everything above makes sense for pairwise skew $n$-planes in $\PP^{2n+1}$: for $p\in L_i$, the $(n+1)$-plane $\langle p,L_k\rangle$ meets $L_j$ in one point, and through $p$ there is a unique line meeting $L_j$ and $L_k$. One obtains a groupoid, a group $\GLL\subseteq\PGL_{n+1}(K)$, collinearly complete sets, and, normalizing $L_0,L_\infty,L_1$ as before, the $n$-planes are graphs of matrices $M_i\in\GL_{n+1}(K)$ and again $\GLL=\langle[M_i-M_j]\rangle$ \cite{FK26} (see also \cite{Ganger}). The geometry, however, becomes surprisingly rigid in characteristic zero. The key observation is the following elementary lemma.

\begin{lemma}[{\cite[Lemma~3.4]{FK26}}]\label{lem:twocircles}
Let $\LL=\{L_\infty,L_0,L_1,L_M\}\subset\PP^{2n+1}_\CC$ be normalized and suppose $\GLL$ is finite. Then $M$ has at most two distinct eigenvalues.
\end{lemma}

\begin{proof}
Both $[M]$ and $[M-I]$ have finite order, so all ratios of eigenvalues of $M$ are roots of unity, and so are all ratios of eigenvalues of $M-I$. Hence the eigenvalues of $M$ lie on a circle centred at $0$ and on a circle centred at $1$. Two distinct circles meet in at most two points.
\end{proof}

Building on this, it is shown in \cite[\S 3]{FK26} that if $\GLL$ is finite and cyclic, then (after a change of basis) all $M_i$ are diagonal with a common two-block decomposition $\CC^{n+1}=U\oplus W$, acting by a scalar on each block. When $\GLL$ is nontrivial, the orbit of a general point meets each $n$-plane in a set of collinear points, and the whole orbit spans a distinguished $\PP^3\subset\PP^{2n+1}$, inside which it is geproci, being collinearly complete with respect to the induced configuration of skew lines \cite[Theorem~3.7, Proposition~3.8]{FK26}.

Under these hypotheses, for every $n\ge2$, a finite union of $m$ distinct general orbits is $(ms,b)$-\emph{geprofi}, where $b=|\LL|$ and $s=|\GLL|$. A general projection to $\PP^{2n}$ is the proper intersection of the projected union of the $n$-planes with an $n$-dimensional variety of degree $ms$, and has $bms$ points \cite[Proposition~3.10 and Corollary~3.11]{FK26}. This is a full intersection in the sense of \cite{POLITUS-P4}.

For a single orbit, the cone over the degree-$s$ plane curve gives a surface in its distinguished $\PP^3$, cutting out the orbit on the induced skew lines. For $n=2$ this surface already has the required dimension. For $n\ge3$, taking a further cone with a general $(n-3)$-plane as vertex gives a degree-$s$ variety of dimension $n$. Its containing $\PP^{n+1}$ meets each original $n$-plane in the corresponding skew line. A projection center outside the hyperplanes spanned by these pairs of linear spaces preserves those intersections. The construction applies to finitely many orbits with the same general center.

The preceding results describe the geometry of finite orbits when the associated group is cyclic. It is natural to ask whether finite non-cyclic groups can also occur.
For odd $n$, such examples can be obtained directly from configurations of skew lines in $\PP^3_{\CC}$.
Indeed, writing $n=2r-1$, a normalized configuration of skew lines in $\PP^3_{\CC}$, described by matrices $M_i$, gives a normalized configuration of pairwise skew $n$-planes in $\PP^{2n+1}_{\CC}$ by replacing each $M_i$ with $\widetilde M_i=M_i\otimes I_r$, since $\det(\widetilde M_i-\widetilde M_j)=\det(M_i-M_j)^r\neq0$. The injective homomorphism
\[
\PGL_2(\CC)\hookrightarrow\PGL_{2r}(\CC),
\qquad [A]\longmapsto[A\otimes I_r],
\]
sends $[M_i-M_j]$ to $[\widetilde M_i-\widetilde M_j]$, hence identifies the associated groups. Thus the non-cyclic finite groups $A_4$, $S_4$ and $A_5$ occur for every odd $n$.
For $n=2$, on the other hand, attempts to produce non-cyclic finite groups over $\CC$ fail for spectral reasons similar to Lemma~\ref{lem:twocircles}, and the tensor construction has no analogue when $n+1$ is odd. This leads to the following conjecture.

\begin{conjecture}[{\cite[Conjecture~3.19]{FK26}}]\label{conj:FK}
Let $n\ge2$ be even, and let $\LL$ be a finite configuration of pairwise skew $n$-planes in $\PP^{2n+1}_{\CC}$. If $\GLL$ is finite, then it is cyclic.
\end{conjecture}

In positive characteristic this rigidity breaks down completely. Over $\FF_2$, the matrix $M=\left(\begin{smallmatrix}1&0&1\\0&0&1\\1&1&0\end{smallmatrix}\right)$ satisfies $M^7=I$ and $M+I=M^5$, so four planes in $\PP^5$ have group $C_7$, but now $M$ has three distinct eigenvalues and the seven points of a general orbit on each plane form a Fano plane rather than a collinear set \cite[Example~4.1]{FK26}. More generally, Singer cycles give cyclic groups of order $q^2+q+1$ whose general orbits span each plane \cite[Proposition~4.4]{FK26}. Finally, there is a configuration of five planes in $\PP^5$ over a field of characteristic $2$ whose group is $\PGL_3(\FF_2)\cong\PSL_2(\FF_7)$, of order $168$; this group does not embed in $\PGL_2(K)$, so the example is genuinely higher-dimensional \cite[Example~4.5, Proposition~4.6]{FK26}.

\section{Reflection configurations}\label{sec:refl}

\noindent The preceding sections describe mechanisms for constructing geproci sets. A complementary question is why certain highly symmetric configurations, discovered in other mathematical settings, should satisfy the same projection property. Reflection groups provide a remarkable testing ground: their root lines are defined by symmetry rather than by a complete-intersection construction, yet several of them turn out to be geproci. The failures are just as instructive as the successes.

Looking back at Table~\ref{tab:examples}, a pattern emerges: in characteristic zero, most of the exceptional geproci sets are made of the \emph{root lines of a finite reflection group} acting on $\CC^4$. In this section we describe these configurations and collect what is known, and what a computer can tell us, about the five primitive complex reflection groups in dimension four.

\subsection{Unitary reflection groups}
Equip $V=\CC^4$ with its standard Hermitian product $\langle\ ,\ \rangle$, and let $U(V)$ be the group of linear maps preserving it. A \emph{unitary reflection} is an element $s\in U(V)$ of finite order which fixes a hyperplane pointwise; it has the form
\[
s(x)=x-(1-\zeta)\frac{\langle r,x\rangle}{\langle r,r\rangle}\,r,
\]
where $\zeta\neq1$ is a root of unity and $r$ is a \emph{root}, orthogonal to the fixed hyperplane.   The \emph{root line} of $s$ is the point $[r]\in\PP^3$; via the Hermitian form it determines, and is determined by, the reflecting hyperplane. For a finite group $G\subset U(V)$ generated by reflections, we call the set of root lines of all reflections in $G$ the \emph{reflection configuration} of $G$. It is a finite subset of $\PP^3$, invariant under the projective image of $G$. Real reflection groups (Coxeter groups) are the case $\zeta=-1$ with real roots; the reflection configuration is then the projectivized root system, each pair of roots $\pm v$ giving one point.

Finite irreducible unitary reflection groups were classified by Shephard and Todd \cite{ShephardTodd54}: there is an infinite family $G(m,p,n)$ of monomial groups, and $34$ exceptional groups $G_4,\dots,G_{37}$; see \cite{LehrerTaylor09} for a modern account. In dimension four the irreducible groups are the $G(m,p,4)$ and the five primitive groups $G_{28},\dots,G_{32}$.

\subsection{The examples}
We describe the reflection configurations in coordinates; $i=\sqrt{-1}$ and $\omega=e^{2\pi i/3}$.
\begin{itemize}[leftmargin=*]
\item $G(2,2,4)=W(D_4)$, of order $192$: the $12$ points $[e_a\pm e_b]$, i.e.\ the $D_4$ configuration of Example~\ref{ex:D4}.
\item $G_{28}=W(F_4)$, of order $1152$: the $24$ points $[e_a\pm e_b]$, $[e_a]$, $[1:\pm1:\pm1:\pm1]$, i.e.\ the $F_4$ configuration $D_4\sqcup D_4'$.
\item $G_{30}=W(H_4)$, of order $14400$: the $60$ points coming from the $120$ vertices of the $600$-cell, i.e.\ the $H_4$ configuration.
\item $G_{31}$, of order $46080$: its $60$ reflections all have order two, and its $60$ root lines can be taken to be
\[
[e_a-i^ke_b]\ (a<b,\ k\in\ZZ_4),\qquad [e_a],\qquad [1:i^\alpha:i^\beta:i^\gamma]\ (\alpha+\beta+\gamma\ \text{even}).
\]
These are the $60$ points of the \emph{Klein configuration}, see \cite{PSS20}, where the relation with $G_{31}$ is explained. They are also exactly the $60$ \emph{stabilizer states} of a system of two qubits, i.e.\ the common eigenvectors of commuting pairs of two-qubit Pauli operators $\sigma_a\otimes\sigma_b$, which are the starting point of \cite{WA11}.
\item $G_{29}$, of order $7680$, is a subgroup of $G_{31}$. Its $40$ reflections have order two, and its root lines can be taken to be the $24$ points $[e_a-i^ke_b]$ together with the $16$ points $[1:i^\alpha:i^\beta:i^\gamma]$ with $\alpha+\beta+\gamma\equiv0\pmod 4$. Thus the reflection configuration of $G_{29}$ is a subset of the Klein configuration.
\item $G_{32}$, of order $155520$, is the symmetry group of the \emph{Witting polytope} \cite{Coxeter74}. Its reflections have order three, and its $40$ root lines are
\[
\begin{gathered}
[e_a],\qquad [0:1:-\omega^\alpha:\omega^\beta],\qquad [-1:0:\omega^\alpha:\omega^\beta],\\
[1:-\omega^\alpha:0:\omega^\beta],\qquad [-1:-\omega^\alpha:-\omega^\beta:0]\qquad(\alpha,\beta\in\ZZ_3).
\end{gathered}
\]
Waegell and Aravind \cite{WA17} showed that these $40$ points are unitarily equivalent to the $40$ spin-$\tfrac32$ states used by Zimba and Penrose \cite{ZP93}: the Penrose configuration \emph{is} the reflection configuration of $G_{32}$.
\end{itemize}

We will return to these configurations in
Section~\ref{sec:KS}, where their geproci properties
will be compared with their orthogonality structures.

\section{A glimpse of Kochen--Specker sets}\label{sec:KS}

\noindent At this point the story takes its most unexpected turn. The root configurations just discussed are also closely related to finite sets of quantum-mechanical rays. Their orthogonality relations were studied for reasons having nothing to do with general projection. The fact that some of these same sets are geproci invites us to ask whether projective incidence and quantum contextuality share a geometric source, rather than merely appearing together by coincidence.

\subsection{Contextuality in a nutshell}
In quantum mechanics, a (projective) measurement on a $4$-level system is described by an orthonormal basis of $\CC^4$; its possible outcomes are the four rays of the basis. A hidden-variable theory that is \emph{non-contextual} would assign to every ray $x$ a value $v(x)\in\{0,1\}$, independent of the basis in which $x$ is measured, so that each basis contains exactly one ray with value $1$. The Kochen--Specker theorem \cite{KS67} says that this is impossible in dimension at least $3$, and its proofs exhibit finite obstructions.

\begin{definition}\label{def:KS}
Let $V$ be $\CC^4$ or $\RR^4$ with its standard Hermitian or Euclidean product. A \emph{context} is a set of four pairwise orthogonal rays, i.e.\ the projectivization of an orthogonal basis. A finite set of rays $Z\subset\PP(V)$, together with a family $\mathcal C$ of contexts contained in $Z$, is a \emph{Kochen--Specker (KS) configuration} if there is no map $v\colon Z\to\{0,1\}$ taking the value $1$ exactly once on each context of $\mathcal C$.
\end{definition}

The simplest way to certify the KS property is a parity count.

\begin{lemma}[Parity criterion]\label{lem:parity}
If $|\mathcal C|$ is odd and every ray of $Z$ belongs to an even number of contexts of $\mathcal C$, then $(Z,\mathcal C)$ is a KS configuration.
\end{lemma}

\begin{proof}
If $v$ existed, counting pairs (context, ray with value $1$ in it) by contexts gives $|\mathcal C|$, which is odd, while counting by rays gives $\sum_x m(x)v(x)$, with $m(x)$ the number of contexts through $x$, which is even.
\end{proof}

Famous examples in dimension four are Peres' configuration of $24$ rays \cite{Peres91}, the $60$ rays coming from the $600$-cell, going back to Aravind and Lee-Elkin (see \cite{WaegellAravind600}), the $40$ rays of Zimba and Penrose \cite{ZP93}, obtained from the dodecahedron via the Majorana representation of spin-$\tfrac32$ states, and the $18$-ray, $9$-context configuration of Cabello, Estebaranz and Garc\'ia-Alcaine \cite{CEG96}. By a theorem of Xu, Chen and G\"uhne, $18$ is the minimum number of rays of a KS set in dimension four \cite{XCG20}. We refer to \cite{BCGKL22} for a modern account of contextuality.

\begin{example}[$G_{29}$ is a KS set]\label{ex:G29KS}
The $40$ root lines of $G_{29}$ of \S\ref{sec:refl} contain exactly $40$ orthonormal bases, each ray lying in $4$ of them. The following $15$ bases involve $30$ rays, each of which appears in exactly two of them:
\[
\begin{array}{llll}
[1:-1:0:0] & [1:1:0:0] & [0:0:1:-i] & [0:0:1:i]\\
{}[1:-1:0:0] & [0:0:1:-1] & [1:1:1:1] & [1:1:-1:-1]\\
{}[1:1:0:0] & [0:0:1:-1] & [1:-1:i:i] & [1:-1:-i:-i]\\
{}[1:i:0:0] & [0:0:1:-i] & [1:-i:1:i] & [1:-i:-1:-i]\\
{}[1:i:0:0] & [0:0:1:i] & [1:-i:i:1] & [1:-i:-i:-1]\\
{}[1:0:-i:0] & [1:0:i:0] & [0:1:0:-1] & [0:1:0:1]\\
{}[1:0:-i:0] & [0:1:0:i] & [1:1:i:-i] & [1:-1:i:i]\\
{}[1:0:1:0] & [0:1:0:-1] & [1:i:-1:i] & [1:-i:-1:-i]\\
{}[1:0:1:0] & [0:1:0:1] & [1:1:-1:-1] & [1:-1:-1:1]\\
{}[1:0:i:0] & [0:1:0:i] & [1:i:-i:1] & [1:-i:-i:-1]\\
{}[1:0:0:-1] & [0:1:-1:0] & [1:1:1:1] & [1:-1:-1:1]\\
{}[1:0:0:-1] & [0:1:1:0] & [1:i:-i:1] & [1:-i:i:1]\\
{}[1:0:0:-i] & [1:0:0:i] & [0:1:-1:0] & [0:1:1:0]\\
{}[1:0:0:-i] & [0:1:-i:0] & [1:i:-1:i] & [1:-i:1:i]\\
{}[1:0:0:i] & [0:1:-i:0] & [1:1:i:-i] & [1:-1:-i:-i]
\end{array}
\]
Orthogonality within each row is checked directly, and since $15$ is odd, Lemma~\ref{lem:parity} shows that these $30$ rays, hence all $40$ root lines of $G_{29}$, form a KS set. A computer search shows that this is a parity proof of minimal size in $G_{29}$: there are $64$ parity proofs with $15$ bases and none with fewer.
\end{example}

\subsection{Why geproci?}
Rays of $\CC^4$ are points of $\PP^3$, so a KS set is in particular a finite set of points in projective space. When the first examples of geproci sets were being collected, it was noticed that several prominent KS sets are geproci \cite[\S8.1]{POLITUS-book}:
\begin{itemize}[leftmargin=*]
\item Peres' $24$ rays are the projectivized $F_4$ root system, which is $(4,6)$-geproci;
\item the $60$ rays of the $600$-cell are the projectivized $H_4$ root system, which is $(6,10)$-geproci;
\item the Zimba--Penrose $40$ rays form a $(5,8)$-geproci set;
\item the $60$ complex rays associated with two qubits, whose KS property is studied in \cite{WA11}, form the Klein configuration, which is $(6,10)$-geproci \cite{PSS20}.
\end{itemize}
All four are reflection configurations (Section~\ref{sec:refl}). On the other hand, a computer calculation shows that the $300$ rays of the $120$-cell, also a KS set, are not geproci \cite[\S8.1]{POLITUS-book}, and the same happens for the $40$ root lines of $G_{29}$ (Table~\ref{tab:refl}), which nevertheless form a KS set (Example~\ref{ex:G29KS}). Is there a reason behind these coincidences? A first answer, explaining $F_4$ and $H_4$ in a uniform way, is given in \cite{Fav26}: in dimension four, part of the orthogonality structure of a KS configuration can be produced by projective incidence on a pair of quadrics.

Table~\ref{tab:refl} brings together the reflection configurations discussed in Section~\ref{sec:refl}, comparing their geproci and Kochen--Specker properties.
The column ``bases'' counts the contexts contained in each configuration.

\begin{table}[ht]
\centering\footnotesize\setlength{\tabcolsep}{3pt}
\begin{tabular}{@{}lrrrcl@{}}
\toprule
group & $|G|$ & root lines & bases & Kochen--Specker & geproci\\
\midrule
$G(2,2,4)=W(D_4)$ & $192$ & $12$ & $3$ & no & $(3,4)$, half grid\\
$G_{28}=W(F_4)$ & $1152$ & $24$ & $24$ & yes \cite{Peres91} & $(4,6)$, half grid\\
$G_{29}$ & $7680$ & $40$ & $40$ & yes, Ex.~\ref{ex:G29KS} & no$^{*}$\\
$G_{30}=W(H_4)$ & $14400$ & $60$ & $75$ & yes \cite{WaegellAravind600} & $(6,10)$, not a half grid\\
$G_{31}$ (Klein) & $46080$ & $60$ & $105$ & yes \cite{WA11} & $(6,10)$, half grid \cite{PSS20}\\
$G_{32}$ (Witting $=$ Penrose) & $155520$ & $40$ & $40$ & yes \cite{ZP93} & $(5,8)^{*}$, not a half grid\\
\bottomrule
\end{tabular}
\medskip
\caption{Reflection configurations in $\PP^3_\CC$. Entries marked $^{*}$ are based on computer calculation.}\label{tab:refl}
\end{table}
So four of the five primitive groups give geproci sets, and in particular two of the three known nontrivial geproci sets in characteristic zero that are not half grids, $H_4$ and the Penrose configuration, are reflection configurations. The exception is $G_{29}$: a computer calculation shows that a general projection of its $40$ root lines does not have the Hilbert function of a complete intersection. Its complement in the Klein configuration is also interesting: the $20$ points $[e_a]$ and $[1:i^\alpha:i^\beta:i^\gamma]$, $\alpha+\beta+\gamma\equiv2\pmod4$, split into five orthonormal bases with $|\langle x,y\rangle|^2=\tfrac14$ for unit representatives $x,y$ of rays in different bases. They form a complete set of \emph{mutually unbiased bases} of $\CC^4$, see \cite{WF89}, and they are not geproci either. Thus
\[
\text{Klein}\ (60,\ (6,10)\text{-geproci})\ =\ G_{29}\ (40,\ \text{not geproci})\ \sqcup\ \text{five MUBs}\ (20,\ \text{not geproci}).
\]
The example shows how fragile the geproci property is: it does not pass to large, highly symmetric subsets.

We stress that this list is descriptive: no reason intrinsic to the reflection group is known for why its reflection configuration is, or is not, geproci. The available explanations are case by case. The configurations of $W(D_4)$, $G_{28}$ and $G_{31}$ are half grids, so their geproci property comes from the groupoid of Section~\ref{sec:skew} (Theorem~\ref{thm:cc-geproci}). $H_4$ and the Penrose configuration are not half grids: for $H_4$ the property is established through unexpected cones \cite{HMNT21,WZ22}, for the Penrose configuration by computer calculation \cite[\S5.3]{POLITUS-book}. The rest of this section gives a uniform construction of $F_4$ and $H_4$ from grids on dual quadrics, which, however, does not involve the reflection groups themselves.

Computer experiments with the imprimitive groups $G(m,p,4)$, $m\ge3$, have not produced geproci sets; see Problem~\ref{prob:reflection}.
\subsection{Polarity and polar secants}
The Euclidean product $h$ on $V=\RR^4$ defines a polarity of $\PP^3(\RR)$: the polar of a point $[v]$ is the plane $\PP(v^\perp)$, and the polar of a line $\ell=\PP(U)$ is the line $\ell^\perp=\PP(U^\perp)$. The following observation is elementary but is the engine of the construction.

\begin{proposition}[Polar-secant principle {\cite[Proposition~2.1]{Fav26}}]\label{prop:polarsecant}
Let $\ell_A=\langle a_1,a_2\rangle$ and $\ell_B=\langle b_1,b_2\rangle$ be lines with $\ell_B=\ell_A^\perp$. If $a_1\perp a_2$ and $b_1\perp b_2$, then $\{a_1,a_2,b_1,b_2\}$ is a context.
\end{proposition}

\begin{proof}
Every ray on $\ell_B$ is orthogonal to every ray on $\ell_A$; together with the two given relations this gives all six orthogonalities.
\end{proof}

So polarity supplies four of the six orthogonality relations of a context for free. If $Q=V(x^tMx)$ is a smooth quadric, its dual quadric, transported to $\PP(V)$ by the polarity, is $Q^\perp=V(y^tM^{-1}y)$, and polar lines are secants of $Q$ and of $Q^\perp$ simultaneously.

\subsection{Dual grids}
Write $V=\RR^2\oplus\RR^2$, $u(\theta)=(\cos\theta,\sin\theta)$, and for $c\in\RR^*$ consider the quadric $Q_c\colon c^2(u_1^2+u_2^2)-(v_1^2+v_2^2)=0$, whose Euclidean dual is $Q_c^\perp\colon (u_1^2+u_2^2)-c^2(v_1^2+v_2^2)=0$. For odd $p,q\ge3$, units $a\in\ZZ_p^*$, $b\in\ZZ_q^*$, and $\alpha=2\pi a/p$, $\beta=2\pi b/q$, $\theta^\pm_{ij}=i\alpha\pm j\beta$, set
\begin{gather*}
A_{ij}=\bigl[u(\theta^-_{ij}):-c\,u(\theta^+_{ij})\bigr]\in Q_c,\qquad B_{ij}=\bigl[c\,u(\theta^-_{ij}):u(\theta^+_{ij})\bigr]\in Q_c^\perp,\qquad 
(i,j)\in\ZZ_p\times\ZZ_q .
\end{gather*}
Both $A=\{A_{ij}\}$ and $B=\{B_{ij}\}$ are $(p,q)$-grids, i.e.\ orbits of a product of two rotations acting on the two rulings. We now restrict to choices of $(a,b)$ satisfying 
$\cos(\alpha-\beta)\cos(\alpha+\beta)<0,$ 
and one chooses $c\in\RR^*$ such that
\[
c^2=-\frac{\cos(\alpha-\beta)}{\cos(\alpha+\beta)},
\]
which makes the two ``diagonal steps'' orthogonal. Then, for each $(i,j)$, the lines $\langle A_{ij},A_{i-1,j-1}\rangle$ and $\langle B_{i,j-1},B_{i-1,j}\rangle$ are polar to each other with orthogonal endpoints, so by Proposition~\ref{prop:polarsecant}
\[
C_{ij}=\{A_{ij},A_{i-1,j-1},B_{i,j-1},B_{i-1,j}\}
\]
is a context. Every ray lies in exactly two of the $pq$ contexts $C_{ij}$, and $pq$ is odd, so Lemma~\ref{lem:parity} applies.

\begin{theorem}[{\cite[Theorem~3.7]{Fav26}}]\label{thm:dualgrid}
For every pair of odd integers $p,q\ge3$ there is an admissible choice of $(a,b)$ for which $Z_{p,q}=A\sqcup B$ consists of $2pq$ distinct rays and, with the contexts $C_{ij}$, is a Kochen--Specker configuration with a parity proof.
\end{theorem}

When $\gcd(p,q)=1$, the Chinese remainder theorem turns $\ZZ_p\times\ZZ_q$ into a single cyclic group, and $Z_{p,q}$ includes, up to orthogonal equivalence, the infinite family of Elford and Lisone\v{k} \cite{EL24}; the dual-grid picture explains their construction projectively and removes the coprimality assumption. For $p=q=3$ and $(a,b)=(1,1)$ one gets $c^2=2$ and
\[
Z_{3,3}\ \simeq_{\mathrm{orth}}\ \text{the Cabello--Estebaranz--Garc\'ia-Alcaine $18$-ray configuration}
\]
\cite[Theorem~5.2]{Fav26}: the minimal KS configuration in dimension four splits into two $(3,3)$-grids on Euclidean-dual quadrics, and its nine contexts are the polar-secant contexts.

\subsection{Collinear completion and the root systems}
Now let $p=q=n$. The quadric $Q_c$ has two \emph{spectral lines} $L_+=\PP(\RR^2\oplus0)$ and $L_-=\PP(0\oplus\RR^2)$, the projectivized eigenspaces of its matrix; they are disjoint from $Q_c$ and polar to each other. Here the geometry of Section~\ref{sec:skew} enters: for a suitable ruling $\mathcal R$ of the grid $A$ (consisting of $n$ skew lines), the set of $n$ points
\[
X_n=\bigl\{P_r=[u(\tfrac{\pi}{2}+\tfrac{2\pi r}{n}):0]\ :\ r\in\ZZ_n\bigr\}\subset L_+
\]
is the \emph{unique smallest} set $X$ such that $A\cup X$ is collinearly complete with respect to the configuration of skew lines $\mathcal R\cup\{L_+\}$ \cite[Theorem~6.2]{Fav26}; the same holds for $B$, and the other ruling gives an analogous set $X_n'=\{P'_s=[0:u(\tfrac{\pi}{2}+\tfrac{2\pi s}{n})]\}\subset L_-$. A grid together with its completion orbit is an instance of the standard construction \cite[Remark~6.3]{Fav26}. The completed configuration
\[
\widehat Z_n=Z_{n,n}\sqcup X_n\sqcup X_n'
\]
consists of $2n(n+1)$ rays. Although the new points are forced by collinearity and not by orthogonality, they create $n^2$ new contexts of the form $\{P_r,P'_s,A_{ij},B_{ij}\}$ \cite[Theorem~6.4]{Fav26}. The first two members of the family are exceptional.

\begin{theorem}[{\cite[Theorems~7.1, 7.3]{Fav26}}]\label{thm:F4H4}
$\widehat Z_3$ is orthogonally equivalent to the projectivized $F_4$ root system, i.e.\ to Peres' $24$ rays. For $(a,b)=(1,2)$, $\widehat Z_5$ is orthogonally equivalent to the projectivized $H_4$ root system.
\end{theorem}

Thus both root systems, which are geproci, emerge as collinear completions of the first two dual-grid KS configurations; for $n=3$ the three points added to each $(3,3)$-grid are the Brianchon points completing it to a $D_4$ (Example~\ref{ex:D4}). The completed configuration $\widehat Z_7(1,2)$ fails to be geproci. An exact computation shows that a projection of its $112$ points lies on no curve of degree $8$ \cite[\S8.6]{Fav26}. Which other completions are geproci remains open (Problem~\ref{prob:KSgeproci}).

\subsection{Beyond the real case}\label{subsec:complexKS}
The dual-grid mechanism is intrinsically \emph{real}: it uses the polarity of $\PP^3(\RR)$ defined by the Euclidean product of $\RR^4$, and all the rays it produces are real. This is why it recovers Peres' $24$ rays and the $600$-cell, but not the two complex reflection configurations of Table~\ref{tab:refl} which are both KS sets and geproci, the Klein and the Penrose configurations. The polar-secant principle (Proposition~\ref{prop:polarsecant}) holds verbatim for a Hermitian product, since $\ell^\perp=\PP(U^\perp)$ is still a line orthogonal to $\ell$; what changes is that the correlation $[v]\mapsto\PP(v^\perp)$ is only semilinear, so the dual of a quadric $V(x^tMx)$ becomes $V(y^t\overline M^{-1}y)$. Whether a Hermitian version of the construction explains these two configurations is open (Problem~\ref{prob:hermitian}).

\section{Open problems}\label{sec:open}

\noindent We return, finally, to the question of the title. The examples above show that a complete intersection after general projection may arise from a grid, from interpolation in positive characteristic, from finite groupoid orbits, or from exceptional symmetry. These mechanisms explain many examples, but they do not yet amount to a classification. The following questions ask where the known constructions end, and which of the unexpected connections can be pushed further.

We collect some open problems, grouped by theme. They are taken from, or suggested by, the papers quoted above.

\subsection*{Geproci sets in characteristic zero}

\begin{problem}[Higher dimension]\label{prob:higherdim}
Is there a nondegenerate geproci set in $\PP^n_\CC$ for some $n\ge4$? \textup{(}\cite[\S8.6]{POLITUS-book}, \cite[Question~6.5]{POLITUS-AS}.\textup{)} Theorem~\ref{thm:ASall} shows that the answer is positive in every positive characteristic, and \cite[Theorem~8.32]{POLITUS-book} excludes type $(2,2,2)$ in $\PP^4_\CC$.
\end{problem}

\begin{problem}[Beyond half grids]\label{prob:nonhalf}
Only three nontrivial geproci sets in $\PP^3_\CC$ which are not half grids are known: $H_4$, the Penrose configuration and a $(10,12)$-geproci set. Are there others? Are there finitely many up to projective equivalence?
\end{problem}

\begin{problem}[Unexpected cones]\label{prob:unexpected}
Does every nontrivial $(a,b)$-geproci set admit unexpected cones of degrees $a$ and $b$? This holds for grids with $3\le a\le b$ \cite{CM21} and for many other examples \cite[Chapter~7]{POLITUS-book}.
\end{problem}

\begin{problem}[Structure]\label{prob:structure}
Does every nontrivial geproci set contain three collinear points? If a geproci set is in linear general position, must it consist of $4$ points? If a geproci set lies on a smooth quadric, must it be a grid? Which nontrivial geproci sets are arithmetically Gorenstein? \textup{(}\cite[Introduction]{POLITUS-book}.\textup{)}
\end{problem}

\subsection*{Groups of configurations of skew lines}

\begin{problem}[Realization and classification]
\label{prob:realization}
Complete the classification, up to projective equivalence,
of configurations of skew lines $\LL\subset\PP^3_K$
with prescribed finite associated group $\GLL$,
initiated in \cite{Fav25} and developed in
\cite{POLITUS-enum}. In particular, classify the
configurations with $\GLL\cong A_5$ over $\mathbb C$.

In characteristic $p>0$, for which prime powers $q=p^e$
can $\PSL_2(\FF_q)$ and $\PGL_2(\FF_q)$ be realized
as associated groups, and can such realizations be
obtained by a uniform construction?
The reductions modulo $p$ studied in \cite{FM26}
provide examples for certain prime values of $q$,
with the distinction between the two groups governed
by the determinant square-class character.
\end{problem}

\begin{problem}[Roots of unity and the standard construction]\label{prob:roots}
Find all $a_0,\dots,a_r,d_0,\dots,d_r\in\CC$ such that $(a_i-a_j)/(d_i-d_j)$ is a root of unity for all $i\ne j$ \cite[Question~3.8]{Fav25}; by Proposition~\ref{prop:cyclic} this describes the configurations with two transversals and finite group. For which $n$ is there $t\in\CC$ such that the lines of the matrices $\{0,\infty\}\cup\widetilde C_n\cup t\,\widetilde C_n$, where $\widetilde C_n=\{\mathrm{diag}(\varepsilon^j,\varepsilon^{-j}): j\in\ZZ_n\}$ and $\varepsilon$ is a primitive $n$-th root of unity, are skew with finite group \cite[Questions~3.16, 3.17]{Fav25}? Examples are known for $n=3$ and $n=5$; the general case remains open.
\end{problem}

\begin{problem}[Skew $n$-planes]\label{prob:nplanes}
Prove or disprove Conjecture~\ref{conj:FK}. Is a finite collinearly complete set with respect to skew $n$-planes in $\PP^{2n+1}$ always geprofi, as asked in \cite[Question~2.16]{FK26}? Section~\ref{subsec:nplanes} settles this for finite unions of general orbits over $\CC$ with a nontrivial finite cyclic group.
\end{problem}

\subsection*{Positive characteristic}

\begin{problem}[Lifting to characteristic zero]\label{prob:lift}
Given the complement $Z$ of a maximal partial spread of $\PP^3(\FF_q)$, when is there a nontrivial geproci set in $\PP^3_\CC$ with the same combinatorics as $Z$ \cite[Question~1]{Ket24}?
\end{problem}

\begin{problem}[Artin--Schreier configurations]\label{prob:AS}
Is there an intrinsic characterization, analogous to Theorem~\ref{thm:ASP3}, of geproci Artin--Schreier configurations on concurrent lines spanning $\PP^n$, $n>3$? How sharp is the regularity bound in the lifting construction, i.e.\ what is the minimum number of points needed on each line? To what extent is the Artin--Schreier structure forced for geproci sets on concurrent lines in $\PP^n$, $n>3$, or in $\PP^3$ when $q<N$, where Example~\ref{ex:nonadditive} shows that it is not? \textup{(}\cite[Questions~6.1--6.3]{POLITUS-AS}.\textup{)}
\end{problem}

\begin{problem}[Exceptional centers]\label{prob:Weddle}
Let $Z\subset\PP^3$ be an $\FF_N$-Artin--Schreier configuration on $q>N$ concurrent lines spanning $\PP^3$. By Theorem~\ref{thm:ASP3}, a general projection fails to be a complete intersection of type $(q,N)$. However, there are exceptional centers detected by the degree-$N$ Weddle condition \cite{POLITUS-Weddle}. Describe the components or the reduced support of the $N$-Weddle scheme of $Z$ in terms of the supporting lines and the Artin--Schreier data \cite[Question~6.4]{POLITUS-AS}.
\end{problem}

\subsection*{Reflection configurations}

\begin{problem}[Which reflection configurations are geproci?]\label{prob:reflection}
Among the reflection configurations of the finite unitary reflection groups acting on $\CC^4$, those of $W(D_4)$, $G_{28}$, $G_{30}$, $G_{31}$ and $G_{32}$ are geproci, while computer calculations indicate that those of $G_{29}$ and of the imprimitive groups $G(m,p,4)$, $m\ge3$, are not (Table~\ref{tab:refl}). Prove this. Is there a criterion, in terms of the group, for the reflection configuration to be geproci? In view of Problem~\ref{prob:higherdim}: is the reflection configuration of some finite reflection group acting on $\CC^n$, $n\ge5$ (for instance $W(E_6)$, $W(E_7)$ or $W(E_8)$), a nondegenerate geproci set in $\PP^{n-1}$?
\end{problem}

\subsection*{Kochen--Specker sets}

\begin{problem}[Which completions are geproci?]\label{prob:KSgeproci}
For which odd $n$ and admissible $(a,b)$ is the completed dual-grid configuration $\widehat Z_n(a,b)$ geproci? Is the answer independent of the Euclidean realization for fixed $n$ \cite[Question~8.6]{Fav26}? Is there a KS set in $\PP^3(\RR)$ which is geproci and does not contain a copy of $F_4$ or of $H_4$? Can the $300$ rays of the $120$-cell, which are not geproci, be extended to a larger geproci set \cite[\S8.1]{POLITUS-book}?
\end{problem}

\begin{problem}[A Hermitian dual-grid construction]\label{prob:hermitian}
Is there an infinite family of parity proofs in $\CC^4$ consisting of two grids on quadrics which are dual with respect to the Hermitian form, and which are not unitarily equivalent to real configurations? What role do such pairs of grids play in the Klein configuration (\S\ref{subsec:complexKS})?
\end{problem}

\begin{problem}[Rigidity at the minimum]\label{prob:KS18}
Is every $18$-ray Kochen--Specker configuration in $\PP^3(\RR)$ projectively equivalent to a union of two $(3,3)$-grids on smooth quadrics? Can the quadrics always be chosen dual with respect to a Euclidean polarity, so that the nine contexts are polar-secant contexts \cite[Question~8.3]{Fav26}?
\end{problem}

\section*{Acknowledgements}
This article is based on the author's talk in the symposium \textit{Interactions of Algebraic Geometry and Commutative Algebra}, organized by Krishna Hanumanthu and Tomasz Szemberg at the Indo--European Conference on  Mathematics  held in Pune in 2026; the author thanks the organizers for the invitation and for the opportunity to contribute to this volume. Most of the results surveyed here were obtained in collaboration with L.~Chiantini, \L.~Farnik, B.~Harbourne,  J.~Migliore, T.~Szemberg and J.~Szpond to whom the author is grateful for many years of joint work, discussions and friendship.  The author is a member of GNSAGA-INdAM.

\section*{Declarations}

\begin{itemize}
\item \textbf{Funding.} The work of the author was supported by the funding PREMIO\_SINGOLI\_RIC\_[2025] from the Department of Engineering, University of Palermo and  by the National Group for Algebraic and Geometric Structures, and their Applications (GNSAGA - INdAM).
\item \textbf{Competing interests.} The author has no competing interests to declare.
\item \textbf{Data availability.} Data sharing is not applicable to this article, as no datasets were generated or analysed.
\item \textbf{Use of AI tools.} The author used the AI assistant Claude (Anthropic) for help in drafting and editing the exposition; the author takes full responsibility for the final text.
\end{itemize}

\end{document}